\documentclass[a4paper,12pt,reqno]{amsart}
\usepackage{amsmath,amsfonts,amssymb,amsthm,enumerate}
\usepackage{hyperref}
\usepackage[utf8]{inputenc}

\newtheorem{lemma}{Lemma}[section]
\newtheorem{theorem}{Theorem}[section]

\newtheorem{corollary}{Corollary}[section]
\newtheorem{remark}{Remark}[section]

\numberwithin{equation}{section}

\newcommand{\cA}{\mathcal{A}}
\newcommand{\cB}{\mathcal{B}}

\newcommand{\fraka}{\mathfrak{a}}
\newcommand{\frakb}{\mathfrak{b}}

\title[q-digamma series]{Parameter Coalescence in Basic Hypergeometric Identities and
$q$-Digamma Series}

\author{Sergei Kalmykov$^{1,2,3}$}  
\address{$^{1}$School of Mathematical Sciences, Shanghai Jiao Tong University, 800 Dongchuan RD, Shanghai 200240, China} 

\address{$^2$Department of Mathematics and Computer Sciences, Saint Petersburg State University, Saint Petersburg, 14 line of Vasilievsky island, 29, 199178, Russia}

\address{$^{3}$
Keldysh Institute of Applied Mathematics 
of Russian Academy of Sciences,
Miusskaya pl., 4,
125047, Moscow,
Russia}

\address{$^{4}$School of Computer Science Engineering and Technology, Bennett University, Greater Noida, India}

\author{Vinay Shukla$^{1,4,\#}$}{\thanks{$^{\#}$Corresponding author} } 
\email{kalmykovsergei@sjtu.edu.cn}
\email{vinayshukla4321@gmail.com, vnshukla01@sjtu.edu.cn}

\allowdisplaybreaks

\begin{document}
\leftline{ \scriptsize \it  }

\begin{abstract}
We study identities containing basic hypergeometric series when two parameters in a duality relation approach an integral difference. Although individual terms of the original relation may be singular, their combined limit leads to series with $q$-digamma factors. Starting from the generalized duality relation for sums of products of ${}_r\Phi_{r-1}$ functions, we express a coalescent limit in terms of regularized basic hypergeometric functions, $q$-digamma series, and a finite correction term. Specializations of these limiting
relations lead to summation formulas. Finally, a separate degeneration of the duality relation at its distinguished argument produces another family of $q$-digamma series identities. These results illustrate how parameter
differentiation and singular parameter coalescence provide 
mechanisms for converting basic hypergeometric transformations and duality relations into identities for $q$-digamma series.
\end{abstract}

\maketitle

\section{Introduction}
Basic hypergeometric series constitute the natural $q$-extensions of
generalized hypergeometric series and form a central part of the modern theory
of special functions.  Their structure is governed by the $q$-shifted
factorial and by transformation, summation, and contiguous relations that
parallel their classical hypergeometric counterparts.

The link with digamma functions appears when a parameter is varied. In an ordinary hypergeometric coefficient, differentiation of a rising factorial produces a difference of digamma values. The same operation on $(q^x;q)_k$ produces a difference of $q$-digamma values. Coalescence is a related mechanism: when two parameter contributions become individually singular, their finite combination may retain the derivatives of the coefficients and prefactors. This is the source of the mixed basic hypergeometric and $q$-digamma expressions examined here. The analogous limiting construction for ordinary hypergeometric functions is used in \cite{Asena_Karp_2025, Kalmykov_Karp_Shukla_2026}.

Series containing digamma factors have a substantial classical literature.
For example, Miller obtained summations for several hypergeometric-type series
containing the digamma function, and Cvijovi\'c subsequently gave direct
derivations and further closed-form summations using differentiation formulas
for Pochhammer symbols and generalized hypergeometric functions
\cite{Miller2006,Cvijovic2008}.  Parameter derivatives of hypergeometric
functions have also been investigated systematically; see, for example,
Ancarani and Gasaneo for derivatives of the Gauss function and Fejzullahu for
generalized hypergeometric functions
\cite{AncaraniGasaneo2009,Fejzullahu2017}.  In the $q$-setting,
Krattenthaler and Srivastava obtained numerous summation formulas for basic
hypergeometric series whose closed forms involve a $q$-analogue of the
digamma function \cite{KrattenthalerSrivastava1996}.  More recently,
El Bachraoui and S\'andor evaluated finite and infinite sums involving
$q$-digamma and $q$-trigonometric functions by means of Jacobi theta-product
identities \cite{ElBachraouiSandor2020}. Recent work on
basic-hypergeometric identities derived from three-term relations provides
additional context for the continuing role of transformations and contiguous
relations in this area \cite{Yamaguchi2026}. These works show that
$q$-digamma/basic-hypergeometric summations already form an established
subject.

For $0<q<1$, the $q$-gamma function
\begin{equation}\label{eq:q-Gamma-def}
\Gamma_q(x)=(1-q)^{1-x}\frac{(q;q)_\infty}{(q^x;q)_\infty},
\end{equation}
is the classical basic analogue of
Euler's gamma function.  Its early development goes back to Jackson
\cite{Jackson1904}; a systematic treatment of its gamma- and beta-function
properties was subsequently given by Askey \cite{Askey1978}.  We write
\begin{equation}\label{eq:q-psi-def}
\psi_q(x)=\frac{d}{dx}\log\Gamma_q(x)
=-\log(1-q)+\log q\sum_{j=0}^{\infty}\frac{q^{x+j}}{1-q^{x+j}},
\end{equation}
for its logarithmic derivative. We use this standard definition and refer to
Salem for a systematic treatment of expansions, recurrence relations, and
integral representations associated with $\psi_q$
\cite{Salem2013}.  Further analytic appearances of the $q$-digamma function
include the work of Berg and Petersen \cite{BergPetersen2013}. 

The principal result is Theorem~\ref{thrm: q-case}. It evaluates the coalescent limit of the identity of \cite[eq. (9)]{Kalmykov_Karp_Kuznetsov_2023} when $\alpha_2=\alpha_1+p$ with integral $p$. Its
specializations yield further identities and summation formulas under further parameter restrictions. Two subsequent results treat the $q$-Euler transformation: the displayed identity \eqref{eq: q-euler-digamma-identity} and the finite coefficient sum that follows it. Theorem~\ref{thrm: second identity} concerns a further degeneration of the duality relation \cite[Proposition 1]{Kalmykov_Karp_Kuznetsov_2023}.

Section~2 introduces the parameter-vector notation, the regularized basic hypergeometric function, and the lemmas used in the limiting arguments. Section~3 contains the generalized coalescence theorem, its specializations, the $q$-Euler-derived identities and coefficient formula. The section concludes with degeneration of the second generalized
basic hypergeometric identity and with specializations obtained from the $q$-Gauss summation formula.

\section{Preliminaries and standard identities}
Throughout the paper we assume \(0<q<1\). For \(a\in\mathbb C\) and \(n\in\mathbb N_0\), the \(q\)-shifted factorials are defined by
\[
(a;q)_n=\prod_{j=0}^{n-1}(1-aq^j), \quad (a;q)_\infty=\prod_{j=0}^{\infty}(1-aq^j),\quad (a;q)_0=1,
\]
For a negative integer \(n\), whenever the denominator is nonzero, we use the standard extension
\[
(a;q)_n=1/(aq^n;q)_{-n}.
\]
We refer to \cite[(1.2.15)]{Gasper_Rahman_2004} for these conventions and related elementary properties of \(q\)-shifted factorials.

We next introduce the vector notation used throughout the paper. Suppose that \(r,s\) are positive integers and
\[
\mathfrak a=(\alpha_1,\ldots,\alpha_r)\in\mathbb C^r,
\qquad
\mathfrak b=(\beta_1,\ldots,\beta_s)\in\mathbb C^s.
\]
The symbol \(\mathfrak a_{[j]}\), where \(1\leq j\leq r\), denotes the vector obtained from \(\mathfrak a\) by deleting its \(j\)-th component:
\[
\mathfrak a_{[j]}
=
(\alpha_1,\ldots,\alpha_{j-1},
 \alpha_{j+1},\ldots,\alpha_r).
\]
For a scalar \(\beta\), we write
\[
\mathfrak a+\beta
=
(\alpha_1+\beta,\ldots,\alpha_r+\beta).
\]
If
\(\mathbf n=(n_1,\ldots,n_r)\in\mathbb Z^r\), we use the abbreviations
\[
(\mathfrak a)_{\mathbf n}
=
(\alpha_1;q)_{n_1}\cdots(\alpha_r;q)_{n_r},
\quad
\Gamma_q(\mathfrak a)
=
\prod_{i=1}^r\Gamma_q(\alpha_i),
\quad
\psi_q(\mathfrak a)
=
\sum_{i=1}^r\psi_q(\alpha_i), \quad \Theta(\mathfrak a;q)=\prod_{i=1}^r\Theta(\alpha_i;q)
\]
and write
\[
q^{\mathfrak a}
=
(q^{\alpha_1},\ldots,q^{\alpha_r}).
\]
Products, quotients, and shifts involving parameter vectors will be understood component-wise whenever no ambiguity can arise. Also, empty products equal $1$ and empty sums equal $0$.

With this notation, we recall the basic hypergeometric series in the normalization of Gasper and Rahman \cite[formula (1.2.22)]{Gasper_Rahman_2004}:
\begin{equation*} 
{_r\Phi_{s}}\left(\!\begin{array}{c} \mathfrak a \\ \mathfrak b   \end{array}\!\vline\,q,z\right)
=\sum_{n=0}^{\infty}\frac{(\alpha_1;q)_n(\alpha_2;q)_n \cdots (\alpha_r;q)_n}{(\beta_1;q)_n (\beta_2;q)_n \cdots (\beta_s;q)_n(q;q)_n} \left[(-1)^n q^{\binom{n}{2}}\right]^{1+s-r}z^n.
\end{equation*}
Here \(r\leq s+1\); in the nonterminating case the series converges for all \(z\) when \(r\leq s\), and for \(|z|<1\) when \(r=s+1\); see \cite[Section~1.2]{Gasper_Rahman_2004}.

For the limiting arguments considered below, it is convenient to use a regularized form of the case \(s=r-1\). We define
\begin{equation}
{}_r\varphi_{r-1} \left(\begin{array}{c}
 q^\mathfrak{a} \\ q^\mathfrak{b} 
\end{array} \middle| q,z\right):= \frac{\Gamma_q(\mathfrak{a})}{\Gamma_q(\mathfrak{b})} {}_r\Phi_{r-1} \left(\begin{array}{c}
 q^\mathfrak{a} \\ q^\mathfrak{b}
\end{array}\middle|q, z \right) = \sum_{k=0}^\infty \frac{\Gamma_q(\mathfrak{a}+k) z^k}{\Gamma_q(\mathfrak{b}+k)\Gamma_q(1+k)}. \label{Define G3}
\end{equation}
Here \(\mathfrak b\in\mathbb C^{r-1}\). An advantage of the regularized form is that it remains finite when some components of \(\mathfrak b\) are non-positive integers, with the corresponding terms interpreted through the reciprocal \(q\)-gamma factors. We suppress the size indices when they are evident from the parameter vectors. Accordingly, \(\Phi\) and \(\varphi\) will denote the generalized basic hypergeometric and its regularized counterpart, respectively.

We now collect the \(q\)-gamma and \(q\)-digamma identities needed in the subsequent parameter-differentiation and coalescence arguments.
The standard recurrence relation for the \(q\)-gamma function,
\[
\Gamma_q(z+1)
=
\frac{1-q^z}{1-q}\Gamma_q(z),
\]
see, for example, \cite[Section~1.10]{Gasper_Rahman_2004} and \cite{Askey1978}, gives by iteration
\begin{align}\label{eq:q-gamma z+k recurrence}
 \frac{\Gamma_q(z+k)}{\Gamma_q(z)}
=
\frac{(q^z;q)_k}{(1-q)^k},
\qquad k\in\mathbb N_0.
\end{align}
This identity will be used repeatedly to pass between \(q\)-shifted factorials and \(q\)-gamma factors. The corresponding logarithmic derivative is the \(q\)-digamma function \(\psi_q\), defined in \eqref{eq:q-psi-def}. Its series representation and related properties may be found, for example, in \cite{Salem2013}. Combining \eqref{eq:q-Gamma-def}, \eqref{eq:q-psi-def}, and \eqref{eq:q-gamma z+k recurrence} gives
\[
\frac{\partial}{\partial x}
\log(q^x;q)_k
=
-\log q
\sum_{j=0}^{k-1}
\frac{q^{x+j}}{1-q^{x+j}}
=
\psi_q(x+k)-\psi_q(x).
\]
Consequently,
\begin{equation}\label{eq:qPochDerivative}
\frac{\partial}{\partial x}(q^x;q)_k
=
(q^x;q)_k
\bigl[\psi_q(x+k)-\psi_q(x)\bigr].
\end{equation}
Formula \eqref{eq:qPochDerivative} is the basic differentiation rule responsible for the occurrence of \(q\)-digamma factors when parameters of basic hypergeometric series are differentiated. We further set
\begin{align}\label{eq: Jacobi triple product}
\Theta(z;q) = (q;q)_\infty (q^z;q)_\infty (q^{1-z};q)_\infty.
\end{align}
This product is the form of the Jacobi triple product; see, for example, \cite[Section~1.6]{Gasper_Rahman_2004}. Combining \eqref{eq: Jacobi triple product} with the definition \eqref{eq:q-Gamma-def} immediately gives the \(q\)-gamma--theta relation
\begin{align}\label{eq:reflection type formula}
\Gamma_q(z)\Gamma_q(1-z)
=
\frac{(1-q)(q;q)^2_\infty}
     {(q^z;q)_\infty (q^{1-z};q)_\infty}
=
\frac{(1-q)(q;q)^3_\infty}{\Theta(z;q)}.
\end{align}
Although \eqref{eq:reflection type formula} plays a role analogous to a reflection formula in the calculations below, it is simply a direct consequence of the product definitions of \(\Gamma_q\) and \(\Theta\). The same product representation yields the quasi-periodicity relation
\begin{align}\label{eq: theta x+1}
\Theta(x+1;q)
=
-q^{-x}\Theta(x;q).
\end{align}
Throughout the paper, we use the convention
$q^x=\exp(x\log q)$, where $\log q$ is real.
We write
\[
\mathcal L_q
=
\mathbb Z+\frac{2\pi i}{\log q}\mathbb Z.
\]
Thus, the zeros of $\Theta(x;q)$ occur precisely at
$x\in\mathcal L_q$, while the poles of $\Gamma_q(x)$
and $\psi_q(x)$ occur at
$x\in-\mathbb N_0+\frac{2\pi i}{\log q}\mathbb Z$. Finally, we introduce the integer parameters that determine the ranges of the finite sums and Laurent polynomials appearing in the main identities. For
\[
\mathbf n=(n_1,n_2,\ldots,n_r)\in\mathbb Z^r,
\qquad
\mathbf m=(m_1,m_2,\ldots,m_r)\in\mathbb Z^r,
\]
we put
\begin{align*}
M&=m_1+m_2+\cdots+m_r,
&
N&=n_1+n_2+\cdots+n_r,
\\
e&=\max\{-1,M-N-r-t+1\},
&
m_{\min}&=\min_{1\leq i\leq r}m_i,
\qquad
n_{\max}=\max_{1\leq i\leq r}n_i.
\end{align*}
These quantities will be used throughout Section~3. We now establish several preliminary lemmas needed to control the singular parameter limits in the proofs of the main results.
\begin{lemma}\label{lm: theta diff}
The following differentiation rule involving multi-term $\Theta$ function, defined by \eqref{eq: Jacobi triple product}  holds:
\begin{align*}
&\frac{\partial}{\partial\epsilon} \frac{q^{(u(1-t))} \Theta({\mathfrak{b}-u};q) z^{-n_2}}{\Theta({u-\mathfrak{a}_{[1,2]}};q)} = \frac{q^{(u(1-t))} \Theta({\mathfrak{b}-u};q) z^{-n_2}}{\Theta({u-\mathfrak{a}_{[1,2]}};q)} \bigg[\sum_{\beta \in \mathfrak{b}} (\psi_q(\beta-u)-\psi_q(1-\beta+u)) \\
&+ \sum_{\alpha \in \mathfrak{a}_{[1,2]} } (\psi_q(u-\alpha)-\psi_q(1-u+\alpha))+(1-t)\ln q \bigg], \quad u=\alpha_1+p+\epsilon.
\end{align*}
\end{lemma}
\begin{proof}
We want to differentiate:
\begin{align*}
F(\epsilon) = \frac{q^{(\alpha_1+p+\epsilon)(1-t)} \Theta({\beta_1-\alpha_1-p-\epsilon};q)\ldots \Theta({\beta_r-\alpha_1-p-\epsilon};q)}{\Theta({\alpha_1+p+\epsilon-\alpha_3};q) \ldots\Theta({\alpha_1+p+\epsilon-\alpha_r};q)}.
\end{align*}
Taking logarithmic derivative, we have
\begin{align}\label{differentiating F epsilon}
&\frac{F'(\epsilon)}{F(\epsilon)} = (1-t)\ln q + \frac{d}{d\epsilon}\ln\Theta({\beta_1-\alpha_1-p-\epsilon};q)+\ldots + \frac{d}{d\epsilon}\ln\Theta({\beta_r-\alpha_1-p-\epsilon};q) \notag\\
&- \frac{d}{d\epsilon}\ln\Theta({\alpha_1+p+\epsilon-\alpha_3};q)-\ldots - \frac{d}{d\epsilon}\ln\Theta({\alpha_1+p+\epsilon-\alpha_r};q).
\end{align}
Let $u = \alpha_1 + p + \epsilon$, so $\dfrac{du}{d\epsilon} = 1$.
For computing $\Theta({c - u};q)$, take logarithm and differentiating with respect to $u$ in the following way:
\begin{align*}
\frac{d}{du} \ln\Theta({c - u};q) &= 0 + \frac{d}{du} \ln({c-u};q)_\infty + \frac{d}{du} \ln({1-c+u};q)_\infty.
\end{align*}
Now, \eqref{eq:qPochDerivative} implies
\begin{align*}
&\frac{d}{du} \ln(q^{c-u};q)_\infty = \sum_{n=0}^\infty \frac{-q^{c-u+n}(-\ln q)}{1 - q^{c-u+n}} = \ln q \sum_{n=0}^\infty \frac{q^{c-u+n}}{1 - q^{c-u+n}}.
\end{align*}
Therefore,
\begin{align*}
\frac{d}{du} \ln\Theta({c - u};q) = \ln q \left[ \sum_{n=0}^\infty \frac{q^{c-u+n}}{1 - q^{c-u+n}} - \sum_{n=0}^\infty \frac{q^{1-c+u+n}}{1 - q^{1-c+u+n}} \right].
\end{align*}
Similarly, 
\begin{align*}
\frac{d}{du} \ln\Theta({u - c};q) = -\ln q \left[ \sum_{n=0}^\infty \frac{q^{u-c+n}}{1 - q^{u-c+n}} - \sum_{n=0}^\infty \frac{q^{1-u+c+n}}{1 - q^{1-u+c+n}} \right].
\end{align*}
Substituting the above two relations in \eqref{differentiating F epsilon}, we obtain
\begin{align*}
&\frac{F'(\epsilon)}{F(\epsilon)} = (1-t)\ln q + \ln q \sum_{i=1}^r \left[ \sum_{n=0}^\infty \frac{q^{\beta_i - u + n}}{1 - q^{\beta_i - u + n}} - \sum_{n=0}^\infty \frac{q^{1 - \beta_i + u + n}}{1 - q^{1 - \beta_i + u + n}} \right] \\
&+ \ln q \sum_{j=3}^r \left[ \sum_{n=0}^\infty \frac{q^{u - \alpha_j + n}}{1 - q^{u - \alpha_j + n}} - \sum_{n=0}^\infty \frac{q^{1 - u + \alpha_j + n}}{1 - q^{1 - u + \alpha_j + n}} \right].
\end{align*}
Using \eqref{eq:q-psi-def},
we convert sums to $q$-digamma functions. After cancellation of $\ln(1-q)$ terms, we obtain the result. 
\end{proof}

\begin{lemma}\label{lm:Q conversions}
For $p \in \mathbb{Z}$ and $\epsilon > 0$, the following relation hold:
\begin{align*}
q^{p+\epsilon}(q^{-p-\epsilon};q)_\infty (q^{1+p+\epsilon};q)_\infty=-(q^{p+\epsilon};q)_\infty (q^{1-p-\epsilon};q)_\infty.
\end{align*}
\end{lemma}
\begin{proof}
Using the relations $ \dfrac{1}{(1-q^{-p-\epsilon})}= \dfrac{-q^{p+\epsilon}}{(1-q^{p+\epsilon} )}$ and $\dfrac{(a;q)_\infty}{(aq;q)_\infty} = 1-a$, and writing 
\begin{align*}
&(q^{-p-\epsilon};q)_\infty (q^{1+p+\epsilon};q)_\infty = (1-q^{-p-\epsilon})(q^{1-p-\epsilon};q)_\infty (q^{1+p+\epsilon};q)_\infty \\
&\qquad = -\frac{(1-q^{p+\epsilon})(q^{1-p-\epsilon};q)_\infty (q^{1+p+\epsilon};q)_\infty}{q^{p+\epsilon}}, \\
\text{and}\quad &(q^{p+\epsilon};q)_\infty (q^{1-p-\epsilon};q)_\infty  = (1-q^{p+\epsilon})(q^{1-p-\epsilon};q)_\infty (q^{1+p+\epsilon};q)_\infty,
\end{align*}
we obtain the desired result.
\end{proof}

\begin{lemma}\label{lm: limit}
For \(p \geq 0\) an integer and \(0<q<1\), the folloing limit relation holds:
\[
\lim_{\epsilon \to 0} \frac{\epsilon}{(q^{1-p-\epsilon};q)_\infty \; (q^{p+\epsilon};q)_\infty}=\frac{(-1)^{p-1} q^{\frac{p(p-1)}{2}}}{\ln q \cdot (q;q)_\infty^2}.
\]
\end{lemma}
\begin{proof}
For $p=0$, using
\[
(q^\epsilon;q)_\infty
=(1-q^\epsilon)(q^{1+\epsilon};q)_\infty
\]
and $1-q^\epsilon=-\epsilon\ln q+O(\epsilon^2)$,
we obtain
\[
\lim_{\epsilon\to0}
\frac{\epsilon}
{(q^{1-\epsilon};q)_\infty(q^\epsilon;q)_\infty}
=-\frac{1}{\ln q\,(q;q)_\infty^2},
\]
which agrees with the asserted formula.
We therefore assume $p\geq1$ in the remainder
of the proof. Since \(p\) is a positive integer,
\[
(q^{p+\epsilon};q)_\infty = \prod_{k=0}^\infty (1 - q^{p+\epsilon+k}).
\]
At \(\epsilon=0\), \(q^{p} < 1\) and no factor vanishes, so 
\[
(q^{p+\epsilon};q)_\infty \to (q^{p};q)_\infty \neq 0.
\]
Writing
\[
(q^{1-p-\epsilon};q)_\infty = \prod_{k=0}^\infty (1 - q^{1-p-\epsilon+k}),
\]
we observe that when \(\epsilon=0\), the factor for \(k = p-1\) becomes $1 - q^{1-p + p-1} = 1 - q^{0} = 0.$
Thus \((q^{1-p};q)_\infty = 0\).  
Near \(\epsilon=0\), write \(k=p-1\) term separately: $1 - q^{1-p-\epsilon + p-1} = 1 - q^{-\epsilon}.$
For small \(\epsilon\), \(q^{-\epsilon} = e^{-\epsilon \ln q} \approx 1 - \epsilon \ln q + O(\epsilon^2)\), so $1 - q^{-\epsilon} \approx \epsilon \ln q + O(\epsilon^2).$
All other factors are nonzero at \(\epsilon=0\), so $(q^{1-p-\epsilon};q)_\infty \approx \epsilon \ln q \cdot C,$
where 
\[
C = \prod_{\substack{k=0\\ k\neq p-1}}^\infty (1 - q^{1-p+k}) \Big|_{\epsilon=0} = \prod_{k=0}^{p-2} (1-q^{1-p+k}) \cdot \prod_{k=p}^{\infty} (1-q^{1-p+k}).
\]
Shifting the index in second product as \(j = k-p\), we get
\[
\prod_{k=p}^{\infty} (1-q^{1-p+k}) = \prod_{j=0}^\infty (1-q^{1+j}) = (q;q)_\infty.
\]
Now, in the first product, \(k\) runs from \(0\) to \(p-2\), theorefore, in the term: \(1-q^{1-p+k}\) if we let \(m = p-1-k\), so \(m\) runs from \(p-1\) down to \(1\) and we obtain
\[
1-q^{1-p+k} = 1 - q^{-m} = 1 - q^{-m}=-q^{-m}(1-q^{m}),
\]
and thus
\[
\prod_{k=0}^{p-2} (1-q^{1-p+k}) = \prod_{m=1}^{p-1} \left[ -q^{-m}(1-q^{m}) \right]
= = (-1)^{p-1} q^{-p(p-1)/2} \prod_{m=1}^{p-1}(1-q^{m}),
\]
since \(\sum_{m=1}^{p-1} m = \frac{p(p-1)}{2}\). Also, \((q^{p};q)_\infty = \frac{(q;q)_\infty}{\prod_{m=1}^{p-1}(1-q^{m})}\). So,
\begin{align*}
(q^{1-p-\epsilon};q)_\infty \; (q^{p+\epsilon};q)_\infty
&\approx \epsilon \ln q \cdot \left[ (-1)^{p-1} q^{-p(p-1)/2} \prod_{m=1}^{p-1}(1-q^{m}) \cdot (q;q)_\infty \right]
\cdot \frac{(q;q)_\infty}{\prod_{m=1}^{p-1}(1-q^{m})}\\
&\approx \epsilon \ln q \cdot (-1)^{p-1} q^{-p(p-1)/2} (q;q)_\infty^2.
\end{align*}
Therefore,
\[
\frac{\epsilon}{(q^{1-p-\epsilon};q)_\infty (q^{p+\epsilon};q)_\infty}
\approx \frac{\epsilon}{\epsilon \ln q \cdot (-1)^{p-1} q^{-p(p-1)/2} (q;q)_\infty^2}= \frac{(-1)^{p-1} q^{p(p-1)/2}}{\ln q \cdot (q;q)_\infty^2},
\]
and this complete the proof.
\end{proof}

\begin{lemma}\label{lm: theta division}
Let $\mathfrak a
=
(\alpha_1,\alpha_1+p,\alpha_3,\ldots,\alpha_r)$ and $p\in\mathbb Z_{\ge0}$. Assume that all theta factors appearing below are nonzero, and define
\begin{align}\label{eq: def W}
W
=
q^{\,t+r-1}
\prod_{i=1}^r q^{\alpha_i-\beta_i}.
\end{align}
Then, 
\begin{equation}\label{eq:theta-quotient-shift}
\dfrac{\Theta(\mathfrak b-\alpha_1-p;q)/\Theta(\alpha_1+p-\mathfrak a_{[1,2]};q)}
      {\Theta(\mathfrak b-\alpha_1;q)/\Theta(\alpha_1-\mathfrak a_{[1,2]};q)}=q^{pt}W^{-p}.
\end{equation}
\end{lemma}
\begin{proof}
Iterating \eqref{eq: theta x+1} $p$ times gives
\begin{equation}\label{eq:theta-positive-shift}
\Theta(x+p;q)
=
(-1)^p
q^{-px-\frac{p(p-1)}2}
\Theta(x;q).
\end{equation}
Replacing $x$ by $x-p$ in
\eqref{eq:theta-positive-shift}, we also obtain
\begin{equation}\label{eq:theta-negative-shift}
\Theta(x-p;q)
=
(-1)^p
q^{px-\frac{p(p+1)}2}
\Theta(x;q).
\end{equation}
We apply \eqref{eq:theta-negative-shift} componentwise to
$\Theta(\mathfrak b-\alpha_1-p;q)$.  Since
$\mathfrak b$ has $r$ components,
\begin{align*}
\Theta(\mathfrak b-\alpha_1-p;q)
&=
\prod_{i=1}^r
\Theta(\beta_i-\alpha_1-p;q)=
(-1)^{pr}
q^{
p\sum_{i=1}^r(\beta_i-\alpha_1)
-\frac{rp(p+1)}2
}
\Theta(\mathfrak b-\alpha_1;q).
\end{align*}
Hence
\begin{equation}\label{eq:theta-b-ratio}
\frac{
\Theta(\mathfrak b-\alpha_1-p;q)
}{
\Theta(\mathfrak b-\alpha_1;q)
}
=
(-1)^{pr}
q^{
p\left(\sum_{i=1}^r\beta_i-r\alpha_1\right)
-\frac{rp(p+1)}2
}.
\end{equation}
Next, apply \eqref{eq:theta-positive-shift} componentwise to
$\Theta(\alpha_1+p-\mathfrak a_{[1,2]};q)$.  Since
$\mathfrak a_{[1,2]}$ has $r-2$ components, we obtain
\begin{equation}\label{eq:theta-a-ratio}
\frac{
\Theta(\alpha_1+p-\mathfrak a_{[1,2]};q)
}{
\Theta(\alpha_1-\mathfrak a_{[1,2]};q)
}
=
(-1)^{p(r-2)}
q^{
-p\left((r-2)\alpha_1-\sum_{i=3}^r\alpha_i\right)
-\frac{(r-2)p(p-1)}2
}.
\end{equation}
Dividing \eqref{eq:theta-b-ratio} by
\eqref{eq:theta-a-ratio}, we find
\begin{equation*}
\dfrac{\Theta(\mathfrak b-\alpha_1-p;q)/\Theta(\alpha_1+p-\mathfrak a_{[1,2]};q)}
      {\Theta(\mathfrak b-\alpha_1;q)/\Theta(\alpha_1-\mathfrak a_{[1,2]};q)}=(-1)^{pr-p(r-2)} q^{E}.
\end{equation*}
where
\begin{align*}
E
={}&
p\left(\sum_{i=1}^r\beta_i-r\alpha_1\right)
-\frac{rp(p+1)}2+
p\left((r-2)\alpha_1-\sum_{i=3}^r\alpha_i\right)
+\frac{(r-2)p(p-1)}2 \\
&=p\left(
\sum_{i=1}^r\beta_i
-
\sum_{i=1}^r\alpha_i
-r+1
\right) \quad \because \sum_{i=1}^r\alpha_i
=
2\alpha_1+p+\sum_{i=3}^r\alpha_i, \quad
\end{align*}
On the other hand, the definition of $W$ yields
\begin{align*}
&W=q^{t+r-1+
\sum_{i=1}^r\alpha_i-
\sum_{i=1}^r\beta_i
}\\
\Longrightarrow \quad & W^{-p}
=
q^{
-p\left(
t+r-1+
\sum_{i=1}^r\alpha_i-
\sum_{i=1}^r\beta_i
\right)}\\
\Longrightarrow \quad & q^{pt}W^{-p}=q^{p\left(
\sum_{i=1}^r\beta_i
-\sum_{i=1}^r\alpha_i
-r+1\right) } =q^E,
\end{align*}
and \eqref{eq:theta-quotient-shift} is proved.
\end{proof}

\section{Main results}
In \cite{Kalmykov_Karp_Kuznetsov_2023}, the first author, together with Dimitrii Karp and Alexey Kuznetsov, established a duality relation for generalized basic hypergeometric series. For $\mathfrak{a} \in \mathbb{C}^r$ satisfying $\alpha_i - \alpha_j \notin \mathbb{Z}$, $\mathfrak{b} \in \mathbb{C}^r$ and $t \in \mathbb{Z}$, according to \cite[eq. (9)]{Kalmykov_Karp_Kuznetsov_2023}, we have
\begin{equation}\label{eq:q-duality-relation}
U_{1}(z;q)=\frac{1}{(Wz;q)_{e+1} (z;q)_{(t)_+}}\sum_{j=-n_{max}}^{e+(t)_+-m_{min}} \delta_j z^j    
\end{equation}
with 
\begin{multline}\label{eq:U-s-definition}
U_{s}(z;q)=\sum_{i=s}^r  \frac{q^{\alpha_i(1-t)}(q^{1-\mathfrak{b}+\alpha_i};q)_{\mathbf{m}-n_i} z^{-n_i}}{(q^{\alpha_i-\mathfrak{a}_{[i]}};q)_{\mathbf{n}_{[i]}-n_i+1}}\\ {}_{r}\Phi_{r-1} \left(\begin{array}{c}
 q^{\mathfrak{b}-\alpha_i}\\ q^{1+\mathfrak{a}_{[i]}-\alpha_i}
\end{array}\middle| Wz \right) {}_{r}\Phi_{r-1} \left(\begin{array}{c}
 q^{1-\mathfrak{b}+\alpha_i+\mathbf{m}-n_i}\\ q^{1-\mathfrak{a}_{[i]}+\alpha_i+\mathbf{n}_{[i]}-n_i}
\end{array}\middle| z \right),
\end{multline}
where the coefficients $\delta_j$ given by \cite[eq. (8)]{Kalmykov_Karp_Kuznetsov_2023} are as follows:
\begin{align}\label{eq:q-delta-j-definition}
&\delta_j = \sum_{\ell=max(-n_{max},j-e-(t)_+-1)}^j (-1)^{j-\ell} \sum_{g+h=j-\ell}\binom{e+1}{h}_q \binom{(t)_+}{g}_q q^{[h(h-1)+g(g-1)]/2} W^h \nonumber\\
&\sum_{i=1}^r \frac{q^{\alpha_i(1-t)}(q^{1-\mathfrak{b}+\alpha_i};q)_{\mathbf{m}+\ell}}{(q^{\alpha_i-\mathfrak{a}_{[i]}};q)_{\mathbf{n}_{[i]}+\ell+1} (q;q)_{\ell+n_i}}{}_{2r}\Phi_{2r-1} \left(\begin{array}{c}
 q^{-\ell-n_i},q^{\mathfrak{b}-\alpha_i}, q^{\mathfrak{a}_{[i]}-\alpha_i-\mathfrak{n}_{[i]}-\ell}\\ q^{\mathfrak{b}-\alpha_i-\mathbf{m}-\ell},q^{1+\mathfrak{a}_{[i]}-\alpha_i}
\end{array}\middle| q^{N-M+r-1+t} \right),
\end{align}
where $W$ is given by \eqref{eq: def W} and $(t)_+=\max\{t,0\}$. In \eqref{eq:q-delta-j-definition}, the summand
corresponding to $i$ is understood to be zero whenever
$\ell+n_i<0$. Indeed, the corresponding contribution
to the coefficient of $z^\ell$ in
\eqref{eq:U-s-definition} is then an empty sum.
This convention is consistent with the derivation of
the duality relation in
\cite[Theorem 1]{Kalmykov_Karp_Kuznetsov_2023}. Formula \eqref{eq:q-duality-relation} is no longer valid when two or more components of $\mathfrak{a}$ differ by an integer, since some of the hypergeometric functions on its left-hand side develop poles. Nevertheless, the right-hand side remains finite, which implies that the singular contributions on the left-hand side must cancel.
In the next theorem, we compute the limiting case of the LHS of this identity and derive an expression where the sum of the product of $\varphi$ functions and $\psi_q$ ($q-$ digamma) functions (both having infinite series expansion) is expressed as a finite sum of products of basic hypergeometric functions and a Laurent polynomial in $z$.

\begin{theorem}\label{thrm: q-case}
Let $r\geq2$, $0<q<1$, $p\in\mathbb Z_{\geq0}$,
$\mathbf m,\mathbf n\in\mathbb Z^r$, and $t\in\mathbb Z$.
Suppose that $\alpha_2=\alpha_1+p$, while
$\alpha_i-\alpha_j\notin\mathcal L_q$ for all
distinct pairs $\{i,j\}\neq\{1,2\}$.
Assume further that
$\beta_j-\alpha_i\notin\mathcal L_q$
for all $1\leq i,j\leq r$. Introduce the vectors
$\mathcal B=1-\mathfrak b+\alpha_1+p$ and
$\mathcal A=1-\mathfrak a_{[1,2]}+\alpha_1+p$,
of dimensions $r$ and $r-2$, respectively.
Let $W$ be given by \eqref{eq: def W}.
Then, whenever $0<|z|<1$ and $|Wz|<1$,
the following identity is valid:
\begin{align}\label{General formula q case}
&\varphi \left(\begin{array}{c}
 q^{\mathcal{B}+\mathbf{m}-n_2}\\q^{1+p+{n}_1-n_2},~ q^{\mathcal{A}+\mathbf{n}_{[1,2]}-n_2}
\end{array} \middle| z\right) \sum_{k=0}^\infty  [\Psi_1(k;q)z^p+\Psi_2(k;q)] z^{k-n_2}\nonumber\\
&+\varphi\left(\begin{array}{c}
 q^{1-\mathcal{B}+p}\\ q^{1+p},~ q^{2-\mathcal{A}+p}
\end{array} \middle| Wz\right) \sum_{k=0}^\infty [ \Psi_3(k;q) z^{p+n_1-n_2} -\Psi_4(k;q)] z^{k-n_1} \nonumber\\
&=\frac{(1-q)^{-(M-N-r)} (q;q)^6_\infty \ln q }{q^{(\alpha_1+p)(1-t)}(-1)^{p-1}q^{p(p-1)/2}}\frac{\Theta({\mathcal{A}-1};q)  }{ \Theta({1-\mathcal{B}};q)}\bigg[\frac{1}{(Wz;q)_{e+1} (z;q)_{(t)_+}}\sum_{j=-n_{max}}^{e+(t)_+-m_{min}} \delta^{(p)}_j z^j - U_3(z;q)\bigg] \nonumber\\
&-W^p z^{p-n_2}\bigg[ (\psi_q(1-\mathcal{B}) -\psi_q(\mathcal{B}))+ (\psi_q(\mathcal{A}-1)-\psi_q(2-\mathcal{A}))-t\ln q \bigg]\nonumber\\
&\times \varphi\left(\begin{array}{c}
 q^{1-\mathcal{B}+p}\\ q^{1+p},~ q^{2-\mathcal{A}+p}
\end{array} \middle| Wz\right) \varphi \left(\begin{array}{c}
 q^{\mathcal{B}+\mathbf{m}-n_2}\\q^{1+p+{n}_1-n_2},~ q^{\mathcal{A}+\mathbf{n}_{[1,2]}-n_2}
\end{array} \middle| z\right),
\end{align}
where $U_{3}(z;q)$ is defined in \eqref{eq:U-s-definition}, the coefficients $\delta^{(p)}_j$ are the continuous limits of \eqref{eq:q-delta-j-definition} as \(\alpha_2\to\alpha_1+p\), and
\begin{align*}
& \Psi_1(k;q) = \frac{[\psi_q(1+p+k)-k\ln q]\Gamma_q(1-\mathcal{B}+p+k) W^{p+k} }{\Gamma_q(1+p+k) \Gamma_q(2-\mathcal{A}+p+k) \Gamma_q(1+k)},\\
&\Psi_2(k;q) =\frac{W^k \Gamma_q(1-\mathcal{B}+k) [\psi_q(1-p+k) + \psi_q(2-\mathcal{A}+k) - \psi_q(1-\mathcal{B}+k)+k\ln q]  } {\Gamma_q(k+1)\Gamma_q(1-p+k)\Gamma_q(2-\mathcal{A}+k)} , \\
&\Psi_3(k;q) =\frac{W^p \Gamma_q(\mathcal{B}+\mathbf{m}-n_2+k) }{\Gamma_q(k+1)\Gamma_q(1+p+{n}_1-n_2+k)\Gamma_q(\mathcal{A}+\mathbf{n}_{[1,2]}-n_2+k)} \\
&\times \bigg[\psi_q(\mathcal{B}+\mathbf{m}-n_2+k)-\psi_q(1+p+n_1-n_2+k) - \psi_q(\mathcal{A}+\mathbf{n}_{[1,2]}-n_2+k)\bigg], \\
&\Psi_4(k;q)= \frac{\psi_q(1-p+{n}_2-n_1+k)\Gamma_q(\mathcal{B}-p+\mathbf{m}-n_1+k) W^p  }{\Gamma_q(1+k)\Gamma_q(1-p+{n}_2-n_1+k)\Gamma_q(\mathcal{A}-p+\mathbf{n}_{[1,2]}-n_1+k)}.
\end{align*}
Whenever a non-positive integer occurs as an argument
of a denominator $q$-gamma function, the corresponding
summand is understood through the continuous extensions
of $1/\Gamma_q(y)$ and $\psi_q(y)/\Gamma_q(y)$,
as explained in the remark following the proof.
\end{theorem}

\begin{proof}
We start by writing the identity \eqref{eq:q-duality-relation} as follows: 
\begin{align}\label{First Identity expansion q case}
&f_1(\epsilon)+f_2(\epsilon)=\frac{1}{(Wz;q)_{e+1} (z;q)_{(t)_+}}\sum_{j=-n_{max}}^{e+(t)_+-m_{min}} \delta_j z^j - U_3(z;q).
\end{align}
Substituting $\alpha_2 =\alpha_1+p+\epsilon $, $p \in \mathbb{Z}_{\geq 0}$ in the LHS of \eqref{First Identity expansion q case}, we obtain
\begin{equation}\label{eq:f1 f2 eps thrm 1}
\left.
\begin{aligned}
&f_1(\epsilon)=g_1(\epsilon)\Phi\left(\begin{array}{c}
 q^{\mathfrak{b}-\alpha_1}\\ q^{1+p+\epsilon},~ q^{1+\mathfrak{a}_{[1,2]}-\alpha_1}
\end{array} \middle| Wz\right)\Phi \left(\begin{array}{c}
 q^{1-\mathfrak{b}+\alpha_1+\mathbf{m}-n_1}\\q^{1-p-\epsilon+{n}_{2}-n_1},~ q^{1-\mathfrak{a}_{[1,2]}+\alpha_1+\mathbf{n}_{[1,2]}-n_1}
\end{array} \middle| z\right),\\
&f_2(\epsilon)=g_2(\epsilon)\Phi\left(\begin{array}{c}
 q^{\mathfrak{b}-\alpha_1-p-\epsilon}\\ q^{1-p-\epsilon},~ q^{1+\mathfrak{a}_{[1,2]}-\alpha_1-p-\epsilon}
\end{array} \middle| Wz\right)\\
&\hspace{5cm}\Phi \left(\begin{array}{c}
 q^{1-\mathfrak{b}+\alpha_1+p+\epsilon+\mathbf{m}-n_2}\\q^{1+p+\epsilon+{n}_{1}-n_2},~ q^{1-\mathfrak{a}_{[1,2]}+\alpha_1+p+\epsilon+\mathbf{n}_{[1,2]}-n_2}
\end{array} \middle| z\right),
\end{aligned} 
\right\}
\end{equation}
where
\begin{equation}\label{eq: g1 g2 eps theorem 1}
\left.
\begin{aligned}
&g_1(\epsilon) = \frac{q^{\alpha_1(1-t)}(q^{1-\mathfrak{b}+\alpha_1};q)_{\mathbf{m}-n_1}z^{-n_1}}{(q^{-p-\epsilon};q)_{{n}_{2}-n_1+1} (q^{\alpha_1-\mathfrak{a}_{[1,2]}};q)_{\mathbf{n}_{[1,2]}-n_1+1}}=\frac{q^{\alpha_1(1-t)}(1-q)^{\mathbf{m}-n_1}}{(1-q)^{(\mathbf{n}_{[1]}-n_1+1)}}\\
&\times \frac{ \Gamma_q(1-\mathfrak{b}+\alpha_1+\mathbf{m}-n_1)\Gamma_q(-p-\epsilon)\Gamma_q(\alpha_1-\mathfrak{a}_{[1,2]})z^{-n_1}}{\Gamma_q(1-\mathfrak{b}+\alpha_1)\Gamma_q(-p-\epsilon+{n}_{2}-n_1+1)\Gamma_q(\alpha_1-\mathfrak{a}_{[1,2]}+\mathbf{n}_{[1,2]}-n_1+1)}, \\
& g_2(\epsilon) = \frac{q^{(\alpha_1+p+\epsilon)(1-t)}(q^{1-\mathfrak{b}+\alpha_1+p+\epsilon};q)_{\mathbf{m}-n_2}z^{-n_2}}{(q^{p+\epsilon};q)_{{n}_{1}-n_2+1} (q^{\alpha_1+p+\epsilon-\mathfrak{a}_{[1,2]}};q)_{\mathbf{n}_{[1,2]}-n_2+1}} =\frac{q^{(\alpha_1+p+\epsilon)(1-t)}(1-q)^{\mathbf{m}-n_2}}{(1-q)^{(\mathbf{n}_{[2]}-n_2+1)}} \\
&\times\frac{\Gamma_q(1-\mathfrak{b}+\alpha_1+p+\epsilon+\mathbf{m}-n_2)\Gamma_q(p+\epsilon)\Gamma_q(\alpha_1+p+\epsilon-\mathfrak{a}_{[1,2]})z^{-n_2}}{\Gamma_q(1-\mathfrak{b}+\alpha_1+p+\epsilon)\Gamma_q(p+\epsilon+{n}_{1}-n_2+1)\Gamma_q(\alpha_1+p+\epsilon-\mathfrak{a}_{[1,2]}+\mathbf{n}_{[1,2]}-n_2+1)},
\end{aligned}
\right\}
\end{equation}
by utilizing \eqref{eq:q-gamma z+k recurrence}. Note that 
\begin{align*}
(1-q)^{\mathbf{m}-n_i}= \prod_{j=1}^r (1-q)^{m-n_i}=(1-q)^{M-rn_i}.
\end{align*}
Therefore,
\begin{align}\label{eq: Cq}
\frac{(1-q)^{\mathbf{m}-n_i} }{(1-q)^{(\mathbf{n}_{[i]}-n_i+1)}(1-q)} = (1-q)^{M-rn_i-(N-1-rn_i+r)-1} = (1-q)^{M-N-r},
\end{align}
which is independent of choice of $i$.
Using the formula \eqref{eq:reflection type formula}
and \eqref{eq: Cq} in \eqref{eq: g1 g2 eps theorem 1}, we have
 \begin{align*}
&g_1(\epsilon) = \frac{ (1-q)^{M-N-r}q^{\alpha_1(1-t)}}{(q;q)^4_\infty (q^{-p-\epsilon};q)_\infty  (q^{1+p+\epsilon};q)_\infty}\frac{ \Theta({\mathfrak{b}-\alpha_1};q)}{\Theta({\alpha_1-\mathfrak{a}_{[1,2]}};q)} \frac{\Gamma_q(\mathfrak{b}-\alpha_1)}{\Gamma_q(1-\alpha_1+\mathfrak{a}_{[1,2]})} \\
& \times\frac{\Gamma_q(1-\mathfrak{b}+\alpha_1+\mathbf{m}-n_1)z^{-n_1}}{\Gamma_q(1+p+\epsilon)\Gamma_q(1-p-\epsilon+{n}_2-n_1)\Gamma_q(1-\mathfrak{a}_{[1,2]}+\alpha_1+\mathbf{n}_{[1,2]}-n_1)}, \\
&g_2(\epsilon) = \frac{ (1-q)^{M-N-r}q^{(\alpha_1+p+\epsilon)(1-t)}}{(q;q)^4_\infty (q^{p+\epsilon};q)_\infty (q^{1-p-\epsilon};q)_\infty}\frac{ \Theta({\mathfrak{b}-\alpha_1-p-\epsilon};q)}{ \Theta({\alpha_1+p+\epsilon-\mathfrak{a}_{[1,2]}};q)} \frac{\Gamma_q(\mathfrak{b}-\alpha_1-p-\epsilon)}{\Gamma_q(1-\alpha_1-p-\epsilon+\mathfrak{a}_{[1,2]})} \\
&\times \frac{\Gamma_q(1-\mathfrak{b}+\alpha_1+p+\epsilon+\mathbf{m}-n_2)z^{-n_2}}{\Gamma_q(1-p-\epsilon)\Gamma_q(1+p+\epsilon+{n}_1-n_2)\Gamma_q(1-\mathfrak{a}_{[1,2]}+\alpha_1+p+\epsilon+\mathbf{n}_{[1,2]}-n_2)}.
\end{align*}
In view of Lemma \ref{lm:Q conversions}, \eqref{Define G3} and using the notation $C_q = \frac{ (1-q)^{M-N-r}}{(q;q)^4_\infty}$, we write the expressions \eqref{eq:f1 f2 eps thrm 1} as 
\begin{align*}
&f_1(\epsilon) = -\frac{h_1(\epsilon)  }{(1-q^{p+\epsilon})(q^{1-p-\epsilon};q)_\infty (q^{1+p+\epsilon};q)_\infty}, \quad
f_2(\epsilon)=\frac{h_2(\epsilon) }{(1-q^{p+\epsilon}) (q^{1-p-\epsilon};q)_\infty (q^{1+p+\epsilon};q)_\infty}, 
\end{align*}
where 
\begin{align*}
&h_1(\epsilon) =C_q \frac{q^{p+\epsilon} q^{\alpha_1(1-t)} \Theta({\mathfrak{b}-\alpha_1};q)z^{-n_1}}{\Theta({\alpha_1-\mathfrak{a}_{[1,2]}};q)} \varphi\left(\begin{array}{c}
 q^{\mathfrak{b}-\alpha_1}\\ q^{1+p+\epsilon},~ q^{1+\mathfrak{a}_{[1,2]}-\alpha_1}
\end{array} \middle| Wz\right)\\
& \hspace{5cm}\times \varphi \left(\begin{array}{c}
 q^{1-\mathfrak{b}+\alpha_1+\mathbf{m}-n_1}\\q^{1-p-\epsilon+{n}_2-n_1},~ q^{1-\mathfrak{a}_{[1,2]}+\alpha_1+\mathbf{n}_{[1,2]}-n_1}
\end{array} \middle| z\right),\\
&h_2(\epsilon) =C_q \frac{q^{(\alpha_1+p+\epsilon)(1-t)} \Theta({\mathfrak{b}-\alpha_1-p-\epsilon};q) z^{-n_2}}{\Theta({\alpha_1+p+\epsilon-\mathfrak{a}_{[1,2]}};q)}\varphi\left(\begin{array}{c}
 q^{\mathfrak{b}-\alpha_1-p-\epsilon}\\ q^{1-p-\epsilon},~ q^{1+\mathfrak{a}_{[1,2]}-\alpha_1-p-\epsilon}
\end{array} \middle| Wz\right) \\
&\hspace{5cm}\times  \varphi \left(\begin{array}{c}
 q^{1-\mathfrak{b}+\alpha_1+p+\epsilon+\mathbf{m}-n_2}\\q^{1+p+\epsilon+{n}_1-n_2},~ q^{1-\mathfrak{a}_{[1,2]}+\alpha_1+p+\epsilon+\mathbf{n}_{[1,2]}-n_2}
\end{array} \middle| z\right) .
\end{align*}
Further, employing Maclaurin's expansion for $f_1(\epsilon)$ and $f_2(\epsilon)$, we get
\begin{align}\label{Limit epsilon q case} 
f_1(\epsilon)+f_2(\epsilon)&= \frac{1}{(1-q^{p+\epsilon})(q^{1-p-\epsilon};q)_\infty (q^{1+p+\epsilon};q)_\infty}[h_2(\epsilon)-h_1(\epsilon)] \nonumber\\
&=\frac{1}{(q^{1-p-\epsilon};q)_\infty (q^{p+\epsilon};q)_\infty}[h_2(0)+ \epsilon h'_2(0)- h_1(0)-\epsilon  h'_1(0)+O(\epsilon^2)] \nonumber\\
&=\frac{\epsilon}{(q^{1-p-\epsilon};q)_\infty (q^{p+\epsilon};q)_\infty} [ h'_2(0)- h'_1(0)+O(\epsilon)]\nonumber\\
& \rightarrow \frac{(-1)^{p-1} q^{p(p-1)/2}}{(q;q)^2_\infty \ln q} [ h'_2(0)-h'_1(0)] ~~{\rm as}~~ \epsilon \rightarrow 0,
\end{align}
where the last equality follows from Lemma \ref{lm: limit} and the fact $h_2(0)=h_1(0)$.  Since, for $p \geq 0$, the first hypergeometric factor in $h_2$ at $\epsilon=0$, we have
\begin{align}\label{eq: first shift}
&\varphi\!\left(\!\!\begin{array}{c}
 q^{\frakb-\alpha_1-p}\\ q^{1-p},~ q^{1+\fraka_{[1,2]}-\alpha_1-p}
\end{array} \middle| Wz\right) =\sum_{k=p}^{\infty} \frac{\Gamma_q(\frakb-\alpha_1-p+k) (Wz)^k}{\Gamma_q(1-p+k)\Gamma_q(1+\fraka_{[1,2]}-\alpha_1-p+k)\Gamma_q(1+k)}  \nonumber\\
&=\sum_{k=0}^{\infty} \frac{(Wz)^p\Gamma_q(\frakb-\alpha_1+k)(Wz)^k}{\Gamma_q(1+p+k)\Gamma_q(1+\fraka_{[1,2]}-\alpha_1+k)\Gamma_q(1+k)} = (Wz)^p\varphi\left(\begin{array}{c}
 q^{\frakb-\alpha_1}\\ q^{1+p},~ q^{1+\fraka_{[1,2]}-\alpha_1}
\end{array} \middle| Wz\right),
\end{align}
which, apart from the factor $(Wz)^p$, agrees with the first factor appearing in $h_1(0)$.
Similarly, evaluating the second hypergeometric factor
in $h_1$ at $\epsilon=0$, we put
$d=p+n_1-n_2\in\mathbb Z$.
Since $1/\Gamma_q(1-d+k)=0$ whenever
$1-d+k$ is a non-positive integer, we obtain
\begin{multline}\label{eq: second shift}
z^{-n_1}
\varphi\left(
\begin{array}{c}
q^{\mathcal B-p+\mathbf m-n_1}\\
q^{1-d},
q^{\mathcal A-p+\mathbf n_{[1,2]}-n_1}
\end{array}
\middle|z
\right)
\\
=
z^{-n_1}
\sum_{k=\max\{0,d\}}^\infty
\frac{
\Gamma_q(\mathcal B-p+\mathbf m-n_1+k)z^k
}{
\Gamma_q(1-d+k)
\Gamma_q(\mathcal A-p+\mathbf n_{[1,2]}-n_1+k)
\Gamma_q(1+k)
}
\\
=
z^{p-n_2}
\sum_{j=\max\{0,-d\}}^\infty
\frac{
\Gamma_q(\mathcal B+\mathbf m-n_2+j)z^j
}{
\Gamma_q(1+j)
\Gamma_q(\mathcal A+\mathbf n_{[1,2]}-n_2+j)
\Gamma_q(1+d+j)
}
\\
=
z^{p-n_2}
\varphi\left(
\begin{array}{c}
q^{\mathcal B+\mathbf m-n_2}\\
q^{1+p+n_1-n_2},
q^{\mathcal A+\mathbf n_{[1,2]}-n_2}
\end{array}
\middle|z
\right).
\end{multline}
Here the second equality follows from the change of
summation index $k=j+d$.
If $d<0$, the terms with $0\leq j<-d$ vanish because
$1/\Gamma_q(1+d+j)=0$.
Consequently, the lower summation limit may be replaced
by zero, and the identity holds for every integer $d$. Taking into consideration Lemma \ref{lm: theta division}, the remaining $q$- power ratio between $h_1(0)$ and $h_2(0)$ is $W^{-p}$, while the series shift contributes $W^p$. Thus, $h_1(0)=h_2(0)$. For $p<0$, the safe formulation is to exchange labels $ 1 \longleftrightarrow 2$, set $p'=-p>0$ and apply the above technique to the relabelled pair.

To evaluate \(h'_1(0)\), we employ the following relation connecting the \(q\)-gamma and \(q\)-digamma functions \cite{Salem_2014}:
\begin{align*}
\psi_q(z) = \frac{\Gamma_q'(z)}{\Gamma_q(z)} \Rightarrow \frac{d}{d\epsilon}\frac{1}{\Gamma_q(z\pm \epsilon)} = \mp \frac{\psi_q (z\pm \epsilon)}{\Gamma_q(z\pm \epsilon)},
\end{align*}
and recall the definitions $\cA=1-\fraka_{[1,2]}+\alpha_1+p$ and $\cB=1-\frakb+\alpha_1+p$. Thus, we get 
\begin{align*}
h'_1(0)
&=
\left.
\frac{\partial}{\partial\epsilon}h_1(\epsilon)
\right|_{\epsilon=0}=
-C_q
\frac{
q^p q^{\alpha_1(1-t)}
\Theta({\mathfrak{b}-\alpha_1};q)z^{-n_1}
}{
\Theta({\alpha_1-\mathfrak{a}_{[1,2]}};q)
}
\Bigg[
\varphi
\left(
\begin{array}{c}
q^{\mathcal B-p+\mathbf m-n_1}
\\
q^{1-p+n_2-n_1},
~
q^{\mathcal A-p+\mathbf n_{[1,2]}-n_1}
\end{array}
\middle|z
\right)
\\
&\times
\sum_{k=0}^{\infty}
\frac{
[\psi_q(1+p+k)-k\ln q]\,
\Gamma_q(1+p-\mathcal B+k)
(Wz)^k
}{
\Gamma_q(1+p+k)
\Gamma_q(2+p-\mathcal A+k)
\Gamma_q(1+k)
}
-
\varphi
\left(
\begin{array}{c}
q^{1+p-\mathcal B}
\\
q^{1+p},
~
q^{2+p-\mathcal A}
\end{array}
\middle|Wz
\right)
\\
&\qquad\qquad\times
\sum_{k=0}^{\infty}
\frac{
\psi_q(1-p+n_2-n_1+k)\,
\Gamma_q(\mathcal B-p+\mathbf m-n_1+k)
z^k
}{
\Gamma_q(1+k)
\Gamma_q(1-p+n_2-n_1+k)
\Gamma_q(\mathcal A-p+\mathbf n_{[1,2]}-n_1+k)
}
\\
&\qquad-
(\ln q)\,
\varphi
\left(
\begin{array}{c}
q^{1+p-\mathcal B}
\\
q^{1+p},
~
q^{2+p-\mathcal A}
\end{array}
\middle|Wz
\right)
\varphi
\left(
\begin{array}{c}
q^{\mathcal B-p+\mathbf m-n_1}
\\
q^{1-p+n_2-n_1},
~
q^{\mathcal A-p+\mathbf n_{[1,2]}-n_1}
\end{array}
\middle|z
\right)
\Bigg].
\end{align*}
To evaluate \(h'_2(0)\), we apply the following differentiation formulas:
\begin{align*}
&\frac{\partial}{\partial\epsilon} \frac{\Gamma_q (\mathfrak{c}+k\pm \epsilon)}{\Gamma_q (\mathfrak{d}+k\pm \epsilon)} = \pm \frac{\Gamma_q (\mathfrak{c}+k\pm \epsilon)}{\Gamma_q (\mathfrak{d}+k\pm \epsilon)} \left[ \sum_{c \in \mathfrak{c}} \psi_q (\mathfrak{c}+k\pm \epsilon) - \sum_{d \in \mathfrak{d}} \psi_q (\mathfrak{d}+k\pm \epsilon)\right],
\end{align*}
and Lemma \ref{lm: theta diff}. Thus, we achieve
\begin{align*}
&h'_2(0)=
C_q
\frac{q^{(\alpha_1+p)(1-t)} \Theta({\mathfrak{b}-\alpha_1-p};q) z^{-n_2}}{\Theta({\alpha_1+p-\mathfrak{a}_{[1,2]}};q)}
\Bigg[
\Big[
\psi_q(1-\mathcal B)-\psi_q(\mathcal B)+\psi_q(\mathcal A-1)
\\
&
-\psi_q(2-\mathcal A)
+(1-t)\ln q
\Big]
\varphi
\left(
\begin{array}{c}
q^{1-\mathcal B}
\\
q^{1-p},
~
q^{2-\mathcal A}
\end{array}
\middle|Wz
\right)
\varphi
\left(
\begin{array}{c}
q^{\mathcal B+\mathbf m-n_2}
\\
q^{1+p+n_1-n_2},
~
q^{\mathcal A+\mathbf n_{[1,2]}-n_2}
\end{array}
\middle|z
\right)
\\
&+
\varphi
\left(
\begin{array}{c}
q^{\mathcal B+\mathbf m-n_2}
\\
q^{1+p+n_1-n_2},
~
q^{\mathcal A+\mathbf n_{[1,2]}-n_2}
\end{array}
\middle|z
\right)
\sum_{k=0}^{\infty}
\frac{
\Gamma_q(1-\mathcal B+k)(Wz)^k
}{
\Gamma_q(1+k)
\Gamma_q(1-p+k)
\Gamma_q(2-\mathcal A+k)
}
\\
&\qquad\qquad\times
\bigg\{
\psi_q(1-p+k)
+
\psi_q(2-\mathcal A+k)
-
\psi_q(1-\mathcal B+k)
+
k\ln q
\bigg\}
\\
&\qquad+
\varphi
\left(
\begin{array}{c}
q^{1-\mathcal B}
\\
q^{1-p},
~
q^{2-\mathcal A}
\end{array}
\middle|Wz
\right)
\sum_{k=0}^{\infty}
\frac{
\Gamma_q(\mathcal B+\mathbf m-n_2+k)z^k
}{
\Gamma_q(1+k)
\Gamma_q(1+p+n_1-n_2+k)
\Gamma_q(\mathcal A+\mathbf n_{[1,2]}-n_2+k)
}
\\
&
\bigg\{
\psi_q(\mathcal B+\mathbf m-n_2+k)
-
\psi_q(1+p+n_1-n_2+k)
-
\psi_q(\mathcal A+\mathbf n_{[1,2]}-n_2+k)
\bigg\}
\Bigg].
\end{align*}
During the limiting procedure, the quantity $W$
depends on $\epsilon$. More precisely,
$W(\epsilon)=W(0)q^\epsilon$.
For simplicity, we continue to write $W$ for
$W(\epsilon)$ before taking the limit, and for $W(0)$
in the resulting limiting expressions.
Taking the limit \(\epsilon\to0\) in \eqref{First Identity expansion q case}, and applying \eqref{Limit epsilon q case} together with the above expressions for \(h'_1(0)\) and \(h'_2(0)\) and the relations \eqref{eq:theta-quotient-shift}, \eqref{eq: first shift}, and \eqref{eq: second shift}, yields \eqref{General formula q case}.
 \end{proof}

 \begin{remark}
Every occurrence of $\psi_q(y)/\Gamma_q(y)$ in the definitions
of $\Psi_j(k;q)$ is to be interpreted as follows when $y$ is a non-positive integer.
Indeed,
\[
\frac{1}{\Gamma_q(y)}
=
(1-q)^{y-1}
\frac{(q^y;q)_\infty}{(q;q)_\infty},
\qquad 0<q<1,
\]
and, away from the poles of $\Gamma_q$,
\[
\frac{\psi_q(y)}{\Gamma_q(y)}
=
-\frac{d}{dy}\left(\frac1{\Gamma_q(y)}\right).
\]
For $n\in\mathbb Z_{\ge0}$, isolating the vanishing factor
$1-q^{y+n}$ in $(q^y;q)_\infty$ gives
\[
\prod_{\substack{k=0\\k\ne n}}^\infty
(1-q^{-n+k})
=
(-1)^n q^{-n(n+1)/2}(q;q)_n(q;q)_\infty.
\]
Consequently,
\begin{align}\label{eq:q-psi-over-gamma-negative}
\left.
\frac{\psi_q(y)}{\Gamma_q(y)}
\right|_{y=-n}
=
(-1)^n q^{-n(n+1)/2}
\frac{(q;q)_n}{(1-q)^{n+1}}\ln q .
\end{align}
 \end{remark}

 \begin{corollary}
Suppose that the assumptions of Theorem~\ref{thrm: q-case} hold, with the additional condition $m_{\min}>e+(t)_++n_{\max}$. Then the Laurent-polynomial sum in
Theorem \ref{thrm: q-case} is empty, and the following identity holds
\begin{align}\label{eq:q-duality-no-delta}
&\varphi
\left(
\begin{array}{c}
q^{\mathcal B+\mathbf m-n_2}\\
q^{1+p+n_1-n_2},
q^{\mathcal A+\mathbf n_{[1,2]}-n_2}
\end{array}
\middle|z
\right)
\sum_{k=0}^{\infty}
[\Psi_1(k;q)z^p+\Psi_2(k;q)]z^{k-n_2}
\notag\\
&\quad+
\varphi
\left(
\begin{array}{c}
q^{1-\mathcal B+p}\\
q^{1+p},q^{2-\mathcal A+p}
\end{array}
\middle|Wz
\right)
\sum_{k=0}^{\infty}
[\Psi_3(k;q)z^{p+n_1-n_2}-\Psi_4(k;q)]z^{k-n_1}
\notag\\
&=
-\frac{(1-q)^{-(M-N-r)} (q;q)^6_\infty \ln q }{q^{(\alpha_1+p)(1-t)}(-1)^{p-1}q^{p(p-1)/2}}\frac{\Theta({\mathcal{A}-1};q)  }{ \Theta({1-\mathcal{B}};q)}
U_3(z;q)
\notag\\
&\quad-
W^pz^{p-n_2}
\bigg[
\bigl\{
\psi_q(1-\mathcal B)-\psi_q(\mathcal B)
\bigr\}+
\bigl\{
\psi_q(\mathcal A-1)-\psi_q(2-\mathcal A)
\bigr\}
-t\ln q
\bigg]
\notag\\
&\qquad\times
\varphi
\left(
\begin{array}{c}
q^{1-\mathcal B+p}\\
q^{1+p},q^{2-\mathcal A+p}
\end{array}
\middle|Wz
\right)
\varphi
\left(
\begin{array}{c}
q^{\mathcal B+\mathbf m-n_2}\\
q^{1+p+n_1-n_2},
q^{\mathcal A+\mathbf n_{[1,2]}-n_2}
\end{array}
\middle|z
\right).
\end{align}
 \end{corollary}
The next corollary is a summation formula.
\begin{corollary}
Let $r=2$, $0<q<1$, $p\in\mathbb Z_{\geq0}$,
$\mathbf n=(0,0)$,
$\mathbf m=(m_1,m_2)\in\mathbb Z^2$,
and $\mathcal B=(b_1,b_2)$, where
$b_i\notin\mathcal L_q$ for $i=1,2$. Suppose that $t\in\mathbb Z$, $t<0$, and
$M:=m_1+m_2<t$.
Assume further that $b_1+b_2=1+p+t-M$, $z=q^{-t}$. Then $W=q^{2t-M}$, $0<z<1$, and
$0<Wz=q^{t-M}<1$, and the following formula holds:
\begin{align*}
&
\mathcal G_{1,q}
\sum_{j=0}^{\infty}\Lambda_{j,q}
+
\mathcal G_{2,q}
\sum_{j=0}^{\infty}\widehat{\Lambda}_{j,q}=
\frac{
(1-q)^{-M}\ln q
}{
q^{(\alpha_1+p)(1-t)}
(-1)^{p-1}q^{p(p-1)/2}
}
\prod_{i=1}^2
\Gamma_q(b_i)\Gamma_q(1-b_i)
\sum_{j=0}^{-m_{\min}-1}
\delta_j^{(p)}q^{-tj}
\nonumber\\
&
-
(Wq^{-t})^p
[\psi_q(1-b_1)-\psi_q(b_1)
+
\psi_q(1-b_2)-\psi_q(b_2)
-t\ln q]
\mathcal G_{1,q}\mathcal G_{2,q}
\nonumber\\
&\quad
+
\mathcal G_{2,q}W^p
\sum_{k=0}^{p-1}
\frac{
z^k
\Gamma_q(b_1-p+m_1+k)
\Gamma_q(b_2-p+m_2+k)
}{
\Gamma_q(1+k)
}
R_{p,k}^{(q)} \nonumber
\\
&-
\mathcal G_{1,q}\sum_{k=0}^{p-1}
\frac{
(Wz)^k
\Gamma_q(1-b_1+k)
\Gamma_q(1-b_2+k)
}{
\Gamma_q(1+k)
}
R_{p,k}^{(q)},
\end{align*}
where
\begin{align*}
&R_{p,k}^{(q)}
=
(-1)^{p-1-k}
q^{-(p-k-1)(p-k)/2}
\frac{(q;q)_{p-k-1}}{(1-q)^{p-k}}
\ln q, \quad 0\le k<p,\\
&\mathcal G_{1,q}
=
\frac{
\Gamma_q(b_1+m_1)
\Gamma_q(b_2+m_2)
\Gamma_q(-t)
}{
\Gamma_q(1+p-b_1-m_1)
\Gamma_q(1+p-b_2-m_2)
},\\
&\mathcal G_{2,q}
=
\frac{
\Gamma_q(1-b_1+p)
\Gamma_q(1-b_2+p)
\Gamma_q(t-M)
}{
\Gamma_q(b_1)\Gamma_q(b_2)
},\\
&\Lambda_{j,q}
=
\frac{
(Wz)^{p+j}
\Gamma_q(1-b_1+p+j)
\Gamma_q(1-b_2+p+j)
}{
\Gamma_q(1+p+j)\Gamma_q(1+j)
}
\nonumber\\
&\times
\Big[
\psi_q(1+j)+\psi_q(1+p+j)
-\psi_q(1-b_1+p+j)-\psi_q(1-b_2+p+j)
+p\ln q
\Big],
\nonumber\\
&\widehat{\Lambda}_{j,q}
=
\frac{
W^pz^{p+j}
\Gamma_q(b_1+m_1+j)
\Gamma_q(b_2+m_2+j)
}{
\Gamma_q(1+j)\Gamma_q(1+p+j)
}
\nonumber\\
&\times
\Big[
\psi_q(b_1+m_1+j)
+\psi_q(b_2+m_2+j)-\psi_q(1+p+j)
-\psi_q(1+j)
\Big].
\nonumber
\end{align*}
\end{corollary}
\begin{proof}
Set $r=2$ and $\mathbf n=(0,0)$, then $\mathcal A=\varnothing$ and $U_3(z;q)=0$ in \eqref{General formula q case}. Furthermore, $e
=\max\{-1,M-t-1\}$ and $(t)_+=0$. Hence $(Wz;q)_{e+1}=1$ and $(z;q)_{(t)_+}=1$. The four coefficients in
Theorem~\ref{thrm: q-case} become
\begin{align*}
\Psi_1(k;q)
={}&
\frac{
W^{p+k}
\Gamma_q(1-b_1+p+k)
\Gamma_q(1-b_2+p+k)
}{
\Gamma_q(1+p+k)\Gamma_q(1+k)
}
\times
[\psi_q(1+p+k)-k\ln q],
\\
\Psi_2(k;q)
={}&
\frac{
W^k
\Gamma_q(1-b_1+k)
\Gamma_q(1-b_2+k)
}{
\Gamma_q(1+k)\Gamma_q(1-p+k)
}
\nonumber\\
&\times
[
\psi_q(1-p+k)
-\psi_q(1-b_1+k)
-\psi_q(1-b_2+k)
+k\ln q
],
\\
\Psi_3(k;q)
={}&
\frac{
W^p
\Gamma_q(b_1+m_1+k)
\Gamma_q(b_2+m_2+k)
}{
\Gamma_q(1+k)\Gamma_q(1+p+k)
}
\nonumber\\
&\times
[
\psi_q(b_1+m_1+k)
+\psi_q(b_2+m_2+k)
-\psi_q(1+p+k)
],
\\
\Psi_4(k;q)
={}&
\frac{
W^p\psi_q(1-p+k)
\Gamma_q(b_1-p+m_1+k)
\Gamma_q(b_2-p+m_2+k)
}{
\Gamma_q(1+k)\Gamma_q(1-p+k)
}.
\end{align*}
We split $\Psi_2(k;q)$ and $\Psi_4(k;q)$ as 
\[
\sum_{k=0}^{\infty}
=
\sum_{k=0}^{p-1}
+
\sum_{k=p}^{\infty},
\]
and employ \eqref{eq:q-psi-over-gamma-negative} in the finite part and in the remaining part, we put $k=p+j$. Hence,
\begin{align}\label{eq: q-gauss result 1}
&\sum_{k=0}^{\infty}
(\Psi_2(k;q)z^k+\Psi_1(k;q)z^{p+k})
=\sum_{k=0}^{p-1}\Psi_2(k;q)z^k+\sum_{k=0}^{\infty}\Psi_2(p+k;q)z^{p+k}+\sum_{k=0}^{\infty}
\Psi_1(k;q)z^{p+k} \nonumber\\
&=
\sum_{k=0}^{p-1}
\frac{
(Wz)^k
\Gamma_q(1-b_1+k)
\Gamma_q(1-b_2+k)
}{
\Gamma_q(1+k)
}
R_{p,k}^{(q)}+\sum_{j=0}^{\infty}\Lambda_{j,q}.
\end{align}
Similarly,
\begin{align}\label{eq: q-gauss result 2}
&\sum_{k=0}^{\infty}
(\Psi_3(k;q)z^{p+k}-\Psi_4(k;q)z^{k})
=\sum_{k=0}^{\infty}
\Psi_3(k;q)z^{p+k}-\sum_{k=0}^{p-1}\Psi_4(k;q)z^k-\sum_{k=0}^{\infty}\Psi_4(p+k;q)z^{p+k} \nonumber\\
&=\sum_{j=0}^{\infty}\widehat{\Lambda}_{j,q}-
W^p
\sum_{k=0}^{p-1}
\frac{
z^k
\Gamma_q(b_1-p+m_1+k)
\Gamma_q(b_2-p+m_2+k)
}{
\Gamma_q(1+k)
}
R_{p,k}^{(q)}.
\end{align}
To express the two basic hypergeometric factors in
$q$-gamma form, we now invoke the
$q$-Gauss summation formula:
\begin{align}\label{eq: q-gauss result 3}
{}_2\varphi_1
\left(
\begin{matrix}
q^a,q^b\\q^c
\end{matrix}
\middle|q^{c-a-b}
\right)
=
\frac{
\Gamma_q(a)\Gamma_q(b)\Gamma_q(c-a-b)
}{
\Gamma_q(c-a)\Gamma_q(c-b)
}.
\end{align}
Since $1+p-(b_1+m_1)-(b_2+m_2)=-t>0$ and $(1+p)-(1-b_1+p)-(1-b_2+p)=t-M > 0$, the claim is proved upon substituting \eqref{eq: q-gauss result 1}, \eqref{eq: q-gauss result 2}, and \eqref{eq: q-gauss result 3} into \eqref{General formula q case}. 
\end{proof}

The following theorem considers once more the case $r=2$ of
\eqref{eq:q-duality-no-delta}. In this case, a particular combination of
$q$-digamma series can be expressed in terms of a single ${}_2\Phi_1$ series.

\begin{theorem}
Let $0<q<1$ and $\mathcal B=(b_1,b_2)$, where
$b_i\notin\mathcal L_q$ for $i=1,2$.
Put $W=q^{b_1+b_2-1}.$
Then, for $|z|<1$ and $|Wz|<1$,
the following identity holds:
\begin{align*}
&
\frac{(Wz;q)_\infty}{(z;q)_\infty}
\sum_{k=0}^\infty
\frac{
(q^{1-b_1};q)_k
(q^{1-b_2};q)_k
(Wz)^k
}{
(q;q)_k(q;q)_k
}
\Big[
2\psi_q(1+k)
-\psi_q(1-b_1+k)
-\psi_q(1-b_2+k)
\Big]
\nonumber\\
&\quad+
\sum_{k=0}^\infty
\frac{
(q^{b_1};q)_k
(q^{b_2};q)_k
z^k
}{
(q;q)_k(q;q)_k
}
\Big[
\psi_q(b_1+k)
+\psi_q(b_2+k)
-2\psi_q(1+k)
\Big]
\nonumber\\
&=
-\Big[
\psi_q(1-b_1)-\psi_q(b_1)
+\psi_q(1-b_2)-\psi_q(b_2)
\Big]
{}_2\Phi_{1}
\left(
\begin{array}{c}
q^{b_1},q^{b_2}\\
q
\end{array}
\middle| z
\right).
\end{align*}
\end{theorem}

\begin{proof}
If $p=t=\mathbf{m}=\mathbf{n}=0$ and $r=2$, then $e=\max\{-1,M-N-r+1\}=-1$. This implies
$\sum_{j=-n_{\max}}^{e+(t)_+-m_{\min}}
\delta_j z^j=0$
and $U_3(z;q)=0$ in \eqref{General formula q case}. Hence, we obtain
\begin{align*}
&
\bigg(
\psi_q(1-\mathcal B)-\psi_q(\mathcal B)
\bigg)
{}_2\varphi_{1}
\left(
\begin{array}{c}
q^{1-\mathcal B}\\
q
\end{array}
\middle| Wz
\right)
{}_2\varphi_{1}
\left(
\begin{array}{c}
q^{\mathcal B}\\
q
\end{array}
\middle| z
\right)
\\
&\quad+
{}_2\varphi_{1}
\left(
\begin{array}{c}
q^{\mathcal B}\\
q
\end{array}
\middle| z
\right)
\sum_{k=0}^\infty
\frac{
\Gamma_q(1-\mathcal B+k)
\left(
2\psi_q(1+k)-\psi_q(1-\mathcal B+k)
\right)
(Wz)^k
}{
\Gamma_q(1+k)^2
}
\\
&\quad+
{}_2\varphi_{1}
\left(
\begin{array}{c}
q^{1-\mathcal B}\\
q
\end{array}
\middle| Wz
\right)
\sum_{k=0}^\infty
\frac{
\Gamma_q(\mathcal B+k)
\left(
\psi_q(\mathcal B+k)-2\psi_q(1+k)
\right)
z^k
}{
\Gamma_q(1+k)^2
}
=0.
\end{align*}
Returning to the standard notation, the preceding equation implies
\begin{align*}
&
\Gamma_q(1-b_1)
\Gamma_q(1-b_2)
{}_2\Phi_{1}
\left(
\begin{array}{c}
q^{1-b_1},q^{1-b_2}\\
q
\end{array}
\middle| Wz
\right)
\\
&\times
\sum_{k=0}^\infty
\frac{
\Gamma_q(b_1+k)
\Gamma_q(b_2+k)
z^k
}{
\Gamma_q(k+1)\Gamma_q(1+k)
}
\Big[
\psi_q(b_1+k)
+\psi_q(b_2+k)
-2\psi_q(1+k)
\Big]+
\\
&
\sum_{k=0}^\infty
\frac{
\Gamma_q(1-b_1+k)
\Gamma_q(1-b_2+k)
(Wz)^k
}{
\Gamma_q(k+1)\Gamma_q(1+k)
}
\Big[
2\psi_q(1+k)
-\psi_q(1-b_1+k)
-\psi_q(1-b_2+k)
\Big]
\\
&\times
\Gamma_q(b_1)
\Gamma_q(b_2)
{}_2\Phi_{1}
\left(
\begin{array}{c}
q^{b_1},q^{b_2}\\
q
\end{array}
\middle| z
\right)=
-\Gamma_q(b_1)
\Gamma_q(b_2)
\Gamma_q(1-b_1)
\Gamma_q(1-b_2)\Big[
\psi_q(1-b_1)
\\
&
-\psi_q(b_1)
+\psi_q(1-b_2)-\psi_q(b_2)
\Big]\times
{}_2\Phi_{1}
\left(
\begin{array}{c}
q^{b_1},q^{b_2}\\
q
\end{array}
\middle| z
\right)
{}_2\Phi_{1}
\left(
\begin{array}{c}
q^{1-b_1},q^{1-b_2}\\
q
\end{array}
\middle| Wz
\right).
\end{align*}

Applying Heine's transformation formula \cite{Gasper_Rahman_2004} for the
${}_2\Phi_{1}$ series, namely,
\begin{multline*}
{}_2\Phi_{1}
\left(
\begin{array}{c}
q^{b_1},q^{b_2}\\
q
\end{array}
\middle| z
\right)
=
\frac{
(q^{b_1+b_2-1}z;q)_\infty
}{
(z;q)_\infty
}
{}_2\Phi_{1}
\left(
\begin{array}{c}
q^{1-b_1},q^{1-b_2}\\
q
\end{array}
\middle|
q^{b_1+b_2-1}z
\right)
\\
=
\frac{
(Wz;q)_\infty
}{
(z;q)_\infty
}
{}_2\Phi_{1}
\left(
\begin{array}{c}
q^{1-b_1},q^{1-b_2}\\
q
\end{array}
\middle| Wz
\right),
\end{multline*}
and cancelling the common factor
${}_2\Phi_{1}
\left(
\begin{array}{c}
q^{1-b_1},q^{1-b_2}\\
q
\end{array}
\middle| Wz
\right)$,
we obtain
\begin{align*}
&
\Gamma_q(1-b_1)
\Gamma_q(1-b_2)
\sum_{k=0}^\infty
\frac{
\Gamma_q(b_1+k)
\Gamma_q(b_2+k)
z^k
}{
\Gamma_q(k+1)\Gamma_q(1+k)
}
\Big[
\psi_q(b_1+k)
+\psi_q(b_2+k)
-2\psi_q(1+k)
\Big]
\\
&+
\frac{
(Wz;q)_\infty
}{
(z;q)_\infty
}
\sum_{k=0}^\infty
\frac{
\Gamma_q(1-b_1+k)
\Gamma_q(1-b_2+k)
(Wz)^k
}{
\Gamma_q(k+1)\Gamma_q(1+k)
}\Big[
2\psi_q(1+k)
-\psi_q(1-b_1+k)
\\
&-\psi_q(1-b_2+k)
\Big]
\Gamma_q(b_1)\Gamma_q(b_2)=
-\Big[
\psi_q(1-b_1)-\psi_q(b_1)
+\psi_q(1-b_2)-\psi_q(b_2)
\Big]
\\
&\qquad\times
\Gamma_q(1-b_1)
\Gamma_q(1-b_2)
\Gamma_q(b_1)
\Gamma_q(b_2)
{}_2\Phi_{1}
\left(
\begin{array}{c}
q^{b_1},q^{b_2}\\
q
\end{array}
\middle| z
\right).
\end{align*}
Dividing each term by $\Gamma_q(1-b_1)
\Gamma_q(b_2)
\Gamma_q(b_1)
\Gamma_q(1-b_2)$
and using the relation \eqref{eq:q-gamma z+k recurrence},
we obtain the desired result.
\end{proof}

We next prove a generalization of the preceding theorem by employing a different method.
 \begin{theorem}
Let $0<q<1$ and $b_1,b_2,c\in\mathbb C$ be such that $q^x\notin\{q^{-j}:j\in\mathbb N_0\}$, $x\in\{b_1,b_2,c,c-b_1,c-b_2\}.$
Then, whenever $|z|<1,~ |q^{b_1+b_2-c}z|<1,$
we have
\begin{align}\label{eq: q-euler-digamma-identity}
&
\frac{(q^{b_1+b_2-c} z;q)_\infty}{(z;q)_\infty}
\sum_{k=0}^{\infty}
\frac{(q^{c-b_1};q)_k(q^{c-b_2};q)_k}
     {(q^c;q)_k(q;q)_k} \Bigl[
\psi_q(c-b_1+k)
+\psi_q(c-b_2+k)
 \nonumber
\\
&-2\psi_q(c+k)
\Bigr]
q^{k(b_1+b_2-c)} z^k+
\sum_{k=0}^{\infty}
\frac{(q^{b_1};q)_k(q^{b_2};q)_k}
     {(q^c;q)_k(q;q)_k} \Bigl(
2\psi_q(c+k)
-\psi_q(b_1+k)
-\psi_q(b_2+k)
\Bigr)
z^k
 \nonumber \\
&=
\Bigl(
\psi_q(c-b_1)
+\psi_q(c-b_2)
-\psi_q(b_1)
-\psi_q(b_2)
\Bigr){}_2\Phi_{1}\left(\begin{array}{c}
 q^{b_1},q^{b_2}\\ q^c
\end{array} \middle| z\right).
\end{align}
 \end{theorem}
 \begin{proof}
Heine's $q$-Euler transformation \cite{Gasper_Rahman_2004} gives
\begin{equation}\label{eq:qEuler}
{}_2\Phi_{1}\left(\begin{array}{c}
 q^{b_1},q^{b_2}\\ q^c
\end{array} \middle| z\right)
= \frac{(q^{b_1+b_2-c} z;q)_\infty}{(z;q)_\infty} {}_2\Phi_{1}\left(\begin{array}{c}
 q^{c-b_1},q^{c-b_2}\\ q^c
\end{array} \middle| q^{b_1+b_2-c}z\right).
\end{equation}
Under the stated parameter and convergence conditions,
both basic hypergeometric series converge locally
uniformly in a neighbourhood of the given parameters.
Hence the parameter differentiations performed below
are justified term by term.
From \eqref{eq:qPochDerivative}, it is easy to find that
\begin{align*}
(\partial_{b_1}+\partial_c)\frac{(q^{b_1+b_2-c} z;q)_\infty}{(z;q)_\infty} = (\partial_{b_2}+\partial_c)\frac{(q^{b_1+b_2-c} z;q)_\infty}{(z;q)_\infty} = 0.
\end{align*}
Applying $\partial_{b_1}+\partial_c$ to the LHS of \eqref{eq:qEuler} and using \eqref{eq:qPochDerivative} gives
\[
(\partial_{b_1}+\partial_c){}_2\Phi_{1}\left(\begin{array}{c}
 q^{b_1},q^{b_2}\\ q^c
\end{array} \middle| z\right)
=
\sum_{k=0}^{\infty}\frac{(q^{b_1};q)_k(q^{b_2};q)_k}
     {(q^c;q)_k(q;q)_k}
\Bigl(
\psi_q(b_1+k)-\psi_q(b_1)
-\psi_q(c+k)+\psi_q(c)
\Bigr)z^k.
\]
On the RHS of \eqref{eq:qEuler}, \eqref{eq:qPochDerivative} gives 
\begin{multline*}
(\partial_{b_1}+\partial_c)\frac{(q^{b_1+b_2-c} z;q)_\infty}{(z;q)_\infty} {}_2\Phi_{1}\left(\begin{array}{c}
 q^{c-b_1},q^{c-b_2}\\ q^c
\end{array} \middle| q^{b_1+b_2-c}z\right)=\frac{(q^{b_1+b_2-c} z;q)_\infty}{(z;q)_\infty}\\
\times\bigg[ \sum_{k=0}^\infty\frac{(q^{c-b_1};q)_k(q^{c-b_2};q)_k}
     {(q^c;q)_k(q;q)_k}\Bigl(
\psi_q(c-b_2+k)-\psi_q(c-b_2)
-\psi_q(c+k)+\psi_q(c)
\Bigr)q^{k(b_1+b_2-c)} z^k\bigg].
\end{multline*}
Using \eqref{eq:qEuler} and rearranging yields
\begin{align}\label{eq:firstDerivative}
&\frac{(q^{b_1+b_2-c} z;q)_\infty}{(z;q)_\infty}\sum_{k=0}^\infty\frac{(q^{c-b_1};q)_k(q^{c-b_2};q)_k}
     {(q^c;q)_k(q;q)_k}\bigl[
\psi_q(c-b_2+k)-\psi_q(c+k)
\bigr]W^k z^k+ \nonumber\\
&\sum_{k=0}^{\infty}\frac{(q^{b_1};q)_k(q^{b_2};q)_k}
     {(q^c;q)_k(q;q)_k} \bigl[
\psi_q(c+k)-\psi_q(b_1+k)
\bigr]z^k=\bigl[
\psi_q(c-b_2)-\psi_q(b_1)
\bigr]{}_2\Phi_{1}\left(\begin{array}{c}
 q^{b_1},q^{b_2}\\ q^c
\end{array} \middle| z\right).
\end{align}
Similarly, application of $\partial_{b_2}+\partial_c$ gives
\begin{align}\label{eq:secondDerivative}
&\frac{(q^{b_1+b_2-c} z;q)_\infty}{(z;q)_\infty}\sum_{k=0}^\infty\frac{(q^{c-b_1};q)_k(q^{c-b_2};q)_k}
     {(q^c;q)_k(q;q)_k}\bigl[
\psi_q(c-b_1+k)-\psi_q(c+k)
\bigr] W^k z^k+\nonumber\\
&\sum_{k=0}^{\infty}\frac{(q^{b_1};q)_k(q^{b_2};q)_k}
     {(q^c;q)_k(q;q)_k} \bigl[
\psi_q(c+k)-\psi_q(b_2+k)
\bigr] z^k=\bigl[
\psi_q(c-b_1)-\psi_q(b_2)
\bigr]{}_2\Phi_{1}\left(\begin{array}{c}
 q^{b_1},q^{b_2}\\ q^c
\end{array} \middle| z\right).
\end{align}
Adding \eqref{eq:firstDerivative} and
\eqref{eq:secondDerivative} gives identity \eqref{eq: q-euler-digamma-identity}.
 \end{proof}

Comparing the coefficients of \(z^k\) on both sides of \eqref{eq: q-euler-digamma-identity} yields the following summation theorem.
 \begin{theorem}
Let $0<q<1$, $n\in\mathbb N_0$, and
$b_1,b_2,c\in\mathbb C$ satisfy
$
q^x\notin\{q^{-j}:j\in\mathbb N_0\},
~
x\in\{b_1,b_2,c,c-b_1,c-b_2\}.
$
In particular, all the $q$-digamma functions appearing
below are finite and all denominator $q$-shifted
factorials are nonzero.
Put $W=q^{b_1+b_2-c}$. Then
\begin{align*}
&\sum_{k=0}^{n}
\frac{
(W;q)_{n-k}
(q^{c-b_1};q)_k
(q^{c-b_2};q)_k
}{
(q;q)_{n-k}
(q^c;q)_k
(q;q)_k
}
\Bigl[
\psi_q(c-b_1+k)
+\psi_q(c-b_2+k)
-2\psi_q(c+k)
\Bigr]W^k
\\
&=
\frac{
(q^{b_1};q)_n(q^{b_2};q)_n
}{
(q^c;q)_n(q;q)_n
}
\Bigl[
\psi_q(b_1+n)
+\psi_q(b_2+n)
-2\psi_q(c+n)
\\
&\hspace{43mm}
+\psi_q(c-b_1)
+\psi_q(c-b_2)
-\psi_q(b_1)
-\psi_q(b_2)
\Bigr].
\end{align*}
 \end{theorem}
\begin{proof}
Choose $z$ in a neighbourhood of zero such that
$|z|<1$ and $|Wz|<1$.
The $q$-binomial theorem \cite[eq. 1.3.2]{Gasper_Rahman_2004} gives
\[
\frac{(Wz;q)_\infty}{(z;q)_\infty}
=
\sum_{m=0}^{\infty}
\frac{(W;q)_m}{(q;q)_m}z^m.
\]
Hence the first term on the left-hand side of \eqref{eq: q-euler-digamma-identity} is
\[
\left(
\sum_{m=0}^{\infty}
\frac{(W;q)_m}{(q;q)_m}z^m
\right)
\left(
\sum_{k=0}^{\infty}
\frac{(q^{c-b_1};q)_k(q^{c-b_2};q)_k}
     {(q^c;q)_k(q;q)_k}C(k) W^k z^k
\right),
\]
where
\[
C(k)=\psi_q(c-b_1+k)+\psi_q(c-b_2+k)-2\psi_q(c+k).
\]
Let \(n = m + k\), so \(m = n - k\) and using the Cauchy product formula, the coefficient of \(z^n\) is
\[
\sum_{k=0}^{n}
\frac{
(W;q)_{n-k}
(q^{c-b_1};q)_k
(q^{c-b_2};q)_k
}{
(q;q)_{n-k}
(q^c;q)_k
(q;q)_k
}
C(k) W^k.
\]
On the other hand, ${}_2\Phi_1
\left(
\begin{array}{c}
q^{b_1},q^{b_2}\\
q^c
\end{array}
\middle|z
\right)
=
\sum_{n=0}^{\infty}
\frac{(q^{b_1};q)_n(q^{b_2};q)_n}
     {(q^c;q)_n(q;q)_n}z^n$, 
so the coefficient of \(z^n\) on the RHS of \eqref{eq: q-euler-digamma-identity} is  
\[
[\psi_q(c-b_1)+\psi_q(c-b_2)
-\psi_q(b_1)-\psi_q(b_2)]\,
\frac{(q^{b_1};q)_n(q^{b_2};q)_n}
     {(q^c;q)_n(q;q)_n}.
\]
The coefficient of $z^n$ in the second series on
the left-hand side of
\eqref{eq: q-euler-digamma-identity} is
\[
\frac{(q^{b_1};q)_n(q^{b_2};q)_n}
     {(q^c;q)_n(q;q)_n}
\left[
2\psi_q(c+n)-\psi_q(b_1+n)-\psi_q(b_2+n)
\right].
\]
Consequently, comparison of the coefficients of $z^n$
and rearrangement give the asserted identity.
\end{proof}

The following identity, given in \cite[Proposition 1]{Kalmykov_Karp_Kuznetsov_2023}, follows as a consequence of the duality relation \eqref{eq:q-duality-relation}:
\begin{align}\label{Second identity}
&\sum_{i=1}^r q^{\alpha_i(1-t)}\frac{(q^{1-\mathfrak{b}+\alpha_i};q)_{\infty}}{(q^{\alpha_i-\mathfrak{a}_{[i]}};q)_{\infty}}{}_r\Phi_{r-1} \left(\begin{array}{c}
 q^{\mathfrak{b}-\alpha_i}\\ q^{1+\mathfrak{a}_{[i]}-\alpha_i}
\end{array} \middle| W\right)=\frac{(q^t;q)_\infty}{(W;q)_{e+1}}\sum_{j=-n_{max}}^{e+(t)_+-m_{min}} \delta_j.
\end{align}
Here, $|W|<1$ and $(q^t;q)_\infty = 0$ for $t \leq 0$. When at least one of the differences $\alpha_i-\alpha_j$ is an integer, identity \eqref{Second identity} is no longer valid, although its right-hand side remains well-defined. We therefore examine the limiting form of the left-hand side when one such difference becomes integral. The resulting relation enables us to express certain $q$-digamma sums in terms of a finite sum involving basic hypergeometric functions and an elementary function.
\begin{theorem}\label{thrm: second identity}
Let $r\geq2$, $0<q<1$, $p\in\mathbb Z_{\geq0}$,
$t\in\mathbb Z$, and
$\mathbf m,\mathbf n\in\mathbb Z^r$.
Let $\mathfrak a=
(\alpha_1,\alpha_1+p,\alpha_3,\ldots,\alpha_r)
\in\mathbb C^r,
~
\mathfrak b=(\beta_1,\ldots,\beta_r)\in\mathbb C^r.$
Assume that
$\alpha_i-\alpha_j\notin\mathcal L_q$
for all distinct pairs $\{i,j\}\neq\{1,2\}$,
and that
$\beta_j-\alpha_i\notin\mathcal L_q$
for all $1\leq i,j\leq r$. Recall that $W=q^{t+r-1}\prod_{i=1}^r q^{\alpha_i-\beta_i}.$ If $|W|<1$, then the following formula holds:
\begin{align}\label{eq: q-limiting second identity}
&Q(p) \theta(q)
\Bigg[  \sum_{k=0}^{p-1}
\frac{
(-1)^{p-k-1}\Gamma_q(\mathfrak b-\alpha_1-p+k)
W^{k-p}
}{
\Gamma_q(1+k)
\Gamma_q(1+\mathfrak a_{[1,2]}-\alpha_1-p+k)
}
q^{-\frac{(p-k-1)(p-k)}2}
\frac{(q;q)_{p-k-1}}
{(1-q)^{p-k}}
\ln q \notag\\
&+ \sum_{k=0}^\infty \frac{\Gamma_q(\mathfrak{b}-\alpha_1+k)\Psi_1(k;q) W^k}{\Gamma_q(1+p+k) \Gamma_q(1+\mathfrak{a}_{[1,2]}-\alpha_1+k) \Gamma_q(1+k)} \Bigg] \notag\\
&=\frac{(q^t;q)_\infty}{(W;q)_{e+1}}\sum_{j=-n_{max}}^{e+(t)_+-m_{min}} \delta^{(p)}_j-\sum_{i=3}^r q^{\alpha_i(1-t)}\frac{(q^{1-\mathfrak{b}+\alpha_i};q)_{\infty}}{(q^{\alpha_i-\mathfrak{a}_{[i]}};q)_{\infty}}\Phi \left(\begin{array}{c}
 q^{\mathfrak{b}-\alpha_i}\\ q^{1+\mathfrak{a}_{[i]}-\alpha_i}
\end{array} \middle| W\right) \notag\\
&-Q(p) \theta(q)
\Psi_2(q)\,
\varphi
\left(
\begin{matrix}
q^{\mathfrak b-\alpha_1}\\
q^{1+p},
q^{1+\mathfrak a_{[1,2]}-\alpha_1}
\end{matrix}
\middle|W
\right) ,
\end{align}
where
\begin{align*}
&Q(p)=\frac{(-1)^{p-1}q^{p(p-1)/2}
(1-q)^{\sum_{i=1}^r\beta_i-\sum_{i=1}^r\alpha_i-r} q^{p+\alpha_1(1-t)}}
{(q;q)_\infty^5\ln q}, \quad \theta(q)= \frac{
\Theta(\mathfrak b-\alpha_1;q)
}{
\Theta(\alpha_1-\mathfrak a_{[1,2]};q)
},\\
& \Psi_1(k;q)=   \psi_q(1+k)+\psi_q(1+p+k) +\psi_q(1+\mathfrak{a}_{[1,2]}-\alpha_1+k) -  \psi_q(\mathfrak{b}-\alpha_1+k)+p \ln q, \\
&\Psi_2(q)=\psi_q(\mathfrak{b}-\alpha_1-p) -\psi_q(1-\mathfrak{b}+\alpha_1+p)+ \psi_q(\alpha_1+p-\mathfrak{a}_{[1,2]})\\
&\qquad -\psi_q(1-\alpha_1-p+\mathfrak{a}_{[1,2]})-t\ln q.
\end{align*}
The coefficients $\delta_j^{(p)}$ are defined by the
same limiting procedure as in
Theorem~\ref{thrm: q-case}.
\end{theorem}

\begin{proof}
We start by writing the identity \eqref{Second identity} as follows: 
\begin{align}\label{eq: rewriting Second identity}
&f_1(\epsilon)+f_2(\epsilon) =\frac{(q^t;q)_\infty}{(W;q)_{e+1}}\sum_{j=-n_{max}}^{e+(t)_+-m_{min}} \delta_j-\sum_{i=3}^r q^{\alpha_i(1-t)}\frac{(q^{1-\mathfrak{b}+\alpha_i};q)_{\infty}}{(q^{\alpha_i-\mathfrak{a}_{[i]}};q)_{\infty}}\Phi \left(\begin{array}{c}
 q^{\mathfrak{b}-\alpha_i}\\ q^{1+\mathfrak{a}_{[i]}-\alpha_i}
\end{array} \middle| W\right).
\end{align}
Substituting $\alpha_2 =\alpha_1+p+\epsilon $, $p \in \mathbb{Z}_{\geq 0}$ in the LHS of \eqref{eq: rewriting Second identity}, we obtain
\begin{align*}
&f_1(\epsilon)=g_1(\epsilon)\Phi \left(\begin{array}{c}
 q^{\mathfrak{b}-\alpha_1}\\ q^{1+p+\epsilon},q^{1+\mathfrak{a}_{[1,2]}-\alpha_1}
\end{array} \middle| W\right),\quad f_2(\epsilon)=g_2(\epsilon)\Phi \left(\begin{array}{c}
 q^{\mathfrak{b}-\alpha_1-p-\epsilon}\\ q^{1-p-\epsilon},q^{1+\mathfrak{a}_{[1,2]}-\alpha_1-p-\epsilon}
\end{array} \middle| W\right),
\end{align*} 
where
\begin{align*}
&g_1(\epsilon) = \frac{q^{\alpha_1(1-t)}(q^{1-\mathfrak{b}+\alpha_1};q)_{\infty}}{(q^{-p-\epsilon};q)_{\infty}(q^{\alpha_1-\mathfrak{a}_{[1,2]}};q)_{\infty}} = \frac{q^{\alpha_1(1-t)} (1-q)^{\mathfrak{b}-\alpha_1}(q;q)_\infty\Gamma_q(-p-\epsilon) \Gamma_q(\alpha_1-\mathfrak{a}_{[1,2]})}{(1-q)^{(1+p+\epsilon) } \Gamma_q(1-\mathfrak{b}+\alpha_1) (1-q)^{1-\alpha_1+\mathfrak{a}_{[1,2]}}}  \\
&=\frac{1}{(1-q)(q;q)^3_\infty}\frac{\Gamma_q(\mathfrak{b}-\alpha_1)}{\Gamma_q(1+p+\epsilon)   \Gamma_q(1-\alpha_1+\mathfrak{a}_{[1,2]})} \frac{q^{\alpha_1(1-t)} (1-q)^{\mathfrak{b}-\alpha_1}}{(1-q)^{(1+p+\epsilon)} (1-q)^{1-\alpha_1+\mathfrak{a}_{[1,2]}}} \\
&\times \frac{ \Theta(\mathfrak{b}-\alpha_1;q)}{ (q^{-p-\epsilon};q)_{\infty} (q^{1+p+\epsilon};q)_{\infty}  \Theta(\alpha_1-\mathfrak{a}_{[1,2]};q) },\\
 &g_2(\epsilon) =\frac{q^{(\alpha_1+p+\epsilon)(1-t)} (1-q)^{\mathfrak{b}-\alpha_1-p-\epsilon}(q;q)_\infty\Gamma_q(p+\epsilon) \Gamma_q(\alpha_1+p+\epsilon-\mathfrak{a}_{[1,2]})}{(1-q)^{(1-p-\epsilon) } \Gamma_q(1-\mathfrak{b}+\alpha_1+p+\epsilon) (1-q)^{1-\alpha_1-p-\epsilon+\mathfrak{a}_{[1,2]}}}\\
 &=\frac{1}{(1-q)(q;q)^3_\infty} \frac{\Gamma_q(\mathfrak{b}-\alpha_1-p-\epsilon)}{\Gamma_q(1-p-\epsilon)   \Gamma_q(1-\alpha_1+\mathfrak{a}_{[1,2]}-p-\epsilon) } \frac{\Theta(\mathfrak{b}-\alpha_1-p-\epsilon;q)}{\Theta(\alpha_1+p+\epsilon-\mathfrak{a}_{[1,2]};q)}\\
 &\times \frac{q^{(\alpha_1+p+\epsilon)(1-t)} (1-q)^{\mathfrak{b}-\alpha_1-p-\epsilon}  }{(1-q)^{(1-p-\epsilon) } (q^{1-p-\epsilon};q)_{\infty} (q^{p+\epsilon};q)_{\infty}  (1-q)^{1-\alpha_1+\mathfrak{a}_{[1,2]}-p-\epsilon}}.
\end{align*} 
Here, we have used the formula \eqref{eq:reflection type formula} and the formula \eqref{eq:q-Gamma-def}. Further, using Lemma \ref{lm:Q conversions}, we can write $f_1(\epsilon)$ and $f_2(\epsilon)$ expressions as 
\begin{align*}
&f_1(\epsilon) = -\frac{h_1(\epsilon) }{(1-q^{p+\epsilon})(q^{1-p-\epsilon};q)_\infty (q^{1+p+\epsilon};q)_\infty}, \quad
f_2(\epsilon)=\frac{h_2(\epsilon)  }{(1-q^{p+\epsilon}) (q^{1-p-\epsilon};q)_\infty (q^{1+p+\epsilon};q)_\infty}, 
\end{align*}
where, if $E_q:=\frac{1}{(1-q)(q;q)^3_\infty}$, 
\begin{align*}
&h_1(\epsilon) = E_q\frac{q^{p+\epsilon}q^{\alpha_1(1-t)} (1-q)^{\mathfrak{b}-\alpha_1}\Theta(\mathfrak{b}-\alpha_1;q)}{(1-q)^{(1+p+\epsilon) } (1-q)^{1-\alpha_1+\mathfrak{a}_{[1,2]}}\Theta(\alpha_1-\mathfrak{a}_{[1,2]};q)} \varphi \left(\begin{array}{c}
 q^{\mathfrak{b}-\alpha_1}\\ q^{1+p+\epsilon},q^{1+\mathfrak{a}_{[1,2]}-\alpha_1}
\end{array} \middle| W\right),\\
&h_2(\epsilon) = E_q\frac{q^{(\alpha_1+p+\epsilon)(1-t)} (1-q)^{\mathfrak{b}-\alpha_1-p-\epsilon} \Theta(\mathfrak{b}-\alpha_1-p-\epsilon;q)}{(1-q)^{(1-p-\epsilon) } (1-q)^{1-\alpha_1-p-\epsilon+\mathfrak{a}_{[1,2]}}\Theta(\alpha_1-\mathfrak{a}_{[1,2]}+p+\epsilon;q)} \\
&\hspace{5cm} \times \varphi \left(\begin{array}{c}
 q^{\mathfrak{b}-\alpha_1-p-\epsilon}\\ q^{1-p-\epsilon},q^{1+\mathfrak{a}_{[1,2]}-\alpha_1-p-\epsilon}
\end{array} \middle| W\right).
\end{align*}  
Expanding $f_1(\epsilon)$ and $f_2(\epsilon)$ with the help of Maclaurin's series as in \eqref{Limit epsilon q case} necessitates the computation of $h'_1(0)$ and $h'_2(0)$ which is done as follows:
\begin{align*}
&h'_1(0) =E_q\frac{q^{p}q^{\alpha_1(1-t)} (1-q)^{\mathfrak{b}-\alpha_1}\Theta(\mathfrak{b}-\alpha_1;q)}{(1-q)^{(1+p) }  (1-q)^{1-\alpha_1+\mathfrak{a}_{[1,2]}} \Theta(\alpha_1-\mathfrak{a}_{[1,2]};q)} \bigg[(\ln q-\ln(1-q) )\times \\
&\varphi \left(\begin{array}{c}
 q^{\mathfrak{b}-\alpha_1}\\ q^{1+p},q^{1+\mathfrak{a}_{[1,2]}-\alpha_1}
\end{array} \middle| W\right)+\sum_{k=0}^\infty \frac{[-\psi_q(1+p+k)+k \ln q]\Gamma_q(\mathfrak{b}-\alpha_1+k)W^k}{\Gamma_q(1+p+k) \Gamma_q(1+\mathfrak{a}_{[1,2]}-\alpha_1+k) \Gamma_q(1+k)} \bigg]
\end{align*}
and
\begin{align*}
&h'_2(0) = E_q\frac{q^{(\alpha_1+p)(1-t)} (1-q)^{\mathfrak{b}-\alpha_1-p} \Theta(\mathfrak{b}-\alpha_1-p;q)}{(1-q)^{(1-p) }  (1-q)^{1-\alpha_1+\mathfrak{a}_{[1,2]}-p}\Theta(\alpha_1-\mathfrak{a}_{[1,2]}+p;q)} \bigg[\Psi_4(q) \times \\
&\varphi \left(\begin{array}{c}
 q^{\mathfrak{b}-\alpha_1-p}\\ q^{1-p},q^{1+\mathfrak{a}_{[1,2]}-\alpha_1-p} 
\end{array} \middle| W\right) +  \sum_{k=0}^\infty \frac{\Gamma_q(\mathfrak{b}-\alpha_1-p+k) \Psi_3(k;q) W^k}{\Gamma_q(k+1)\Gamma_q(1-p+k)\Gamma_q(1+\mathfrak{a}_{[1,2]}-\alpha_1-p+k)} \bigg],
\end{align*}
where 
\begin{align*}
& \Psi_3(k;q)=   \psi_q(1-p+k) +\sum_{\alpha \in \mathfrak{a}_{[1,2]}}\psi_q(1+\alpha-\alpha_1-p+k) - \sum_{\beta \in \mathfrak{b}} \psi_q(\mathfrak{b}-\alpha_1-p+k)+k \ln q, \\
&\Psi_4(q)= \sum_{\beta \in \mathfrak{b}} (\psi_q(\beta-\alpha_1-p) -\psi_q(1-\beta+\alpha_1+p))+ \sum_{\alpha \in \mathfrak{a}_{[1,2]} } (\psi_q(\alpha_1+p-\alpha)\\
&-\psi_q(1-\alpha_1-p+\alpha))+(1-t)\ln q-\ln(1-q).
\end{align*}
The fact that $h_1(0)=h_2(0)$ is used while Maclaurin's series expansion. This holds by observing
\begin{multline}\label{eq: h1 h2 const common}
\frac{q^{p}q^{\alpha_1(1-t)} (1-q)^{\mathfrak{b}-\alpha_1}}{(1-q)^{(1+p) } (1-q)^{1-\alpha_1+\mathfrak{a}_{[1,2]}} } = \frac{q^{(\alpha_1+p)(1-t)} (1-q)^{\mathfrak{b}-\alpha_1-p} }{(1-q)^{(1-p) }  (1-q)^{1-\alpha_1+\mathfrak{a}_{[1,2]}-p}} \times q^{pt} \\
=q^{p+\alpha_1(1-t)}(1-q)^{\sum_{i=1}^r\beta_i-\sum_{i=1}^r\alpha_i-r+1},
\end{multline}
applying Lemma \eqref{lm: theta division} and adjusting a $W^p$ obtained from
\begin{align}\label{eq: third shift}
&\varphi\!\left(\!\!\begin{array}{c}
 q^{\frakb-\alpha_1-p}\\ q^{1-p},~ q^{1+\fraka_{[1,2]}-\alpha_1-p}
\end{array} \middle| W\right) = W^p\varphi\left(\begin{array}{c}
 q^{\frakb-\alpha_1}\\ q^{1+p},~ q^{1+\fraka_{[1,2]}-\alpha_1}
\end{array} \middle| W\right).
\end{align}
Now, substituting the expression of $h'_1(0)$ and $h'_2(0)$, first into \eqref{Limit epsilon q case} and then into \eqref{eq: rewriting Second identity}, we obtain
\begin{align*}
&\frac{(-1)^{p-1} q^{p(p-1)/2}}{(1-q)(q;q)^5_\infty \ln q} \bigg[ q^{p+\alpha_1(1-t)}(1-q)^{\sum_{i=1}^r\beta_i-\sum_{i=1}^r\alpha_i-r+1}\times q^{-pt}\times \frac{\Theta(\mathfrak{b}-\alpha_1;q)}{\Theta(\alpha_1-\mathfrak{a}_{[1,2]};q)} q^{pt}W^{-p} \\
&\bigg\{\Psi_4(q) W^p \varphi \left(\begin{array}{c}
 q^{\mathfrak{b}-\alpha_1}\\ q^{1+p},q^{1+\mathfrak{a}_{[1,2]}-\alpha_1} 
\end{array} \middle| W\right)+  \sum_{k=0}^\infty \frac{\Gamma_q(\mathfrak{b}-\alpha_1-p+k) \Psi_3(k;q) W^k}{\Gamma_q(k+1)\Gamma_q(1-p+k)\Gamma_q(1+\mathfrak{a}_{[1,2]}-\alpha_1-p+k)} \bigg\}\\
&-q^{p+\alpha_1(1-t)}(1-q)^{\sum_{i=1}^r\beta_i-\sum_{i=1}^r\alpha_i-r+1} \frac{\Theta(\mathfrak{b}-\alpha_1;q)}{\Theta(\alpha_1-\mathfrak{a}_{[1,2]};q)} \bigg[(\ln q-\ln(1-q) )  \\
&\varphi \left(\begin{array}{c}
 q^{\mathfrak{b}-\alpha_1}\\ q^{1+p},q^{1+\mathfrak{a}_{[1,2]}-\alpha_1}
\end{array} \middle| W\right)+\sum_{k=0}^\infty \frac{[-\psi_q(1+p+k)+k \ln q]\Gamma_q(\mathfrak{b}-\alpha_1+k)W^k}{\Gamma_q(1+p+k) \Gamma_q(1+\mathfrak{a}_{[1,2]}-\alpha_1+k) \Gamma_q(1+k)} \bigg] \bigg]\\
&=\frac{(q^t;q)_\infty}{(W;q)_{e+1}}\sum_{j=-n_{max}}^{e+(t)_+-m_{min}} \delta_j-\sum_{i=3}^r q^{\alpha_i(1-t)}\frac{(q^{1-\mathfrak{b}+\alpha_i};q)_{\infty}}{(q^{\alpha_i-\mathfrak{a}_{[i]}};q)_{\infty}}\Phi \left(\begin{array}{c}
 q^{\mathfrak{b}-\alpha_i}\\ q^{1+\mathfrak{a}_{[i]}-\alpha_i}
\end{array} \middle| W\right),
\end{align*}
where we have used \eqref{eq: h1 h2 const common}, \eqref{eq: third shift}, \eqref{eq:theta-quotient-shift} and Lemma \ref{lm: limit}. Recalling the definition of $\Psi_2(q)$ and the notations from the Theorem \eqref{thrm: second identity} and grouping the series containing $q$-digamma function on the LHS and the $\varphi$ function on the RHS, the last equation simplifies to
\begin{align*}
&Q(p) \theta(q)
\Bigg[  \sum_{k=0}^\infty \frac{\Gamma_q(\mathfrak{b}-\alpha_1-p+k) \Psi_3(k;q) W^{k-p}}{\Gamma_q(k+1)\Gamma_q(1-p+k)\Gamma_q(1+\mathfrak{a}_{[1,2]}-\alpha_1-p+k)} \\
&- \sum_{k=0}^\infty \frac{[-\psi_q(1+p+k)+k \ln q]\Gamma_q(\mathfrak{b}-\alpha_1+k)W^k}{\Gamma_q(1+p+k) \Gamma_q(1+\mathfrak{a}_{[1,2]}-\alpha_1+k) \Gamma_q(1+k)} \Bigg] \\
&=\frac{(q^t;q)_\infty}{(W;q)_{e+1}}\sum_{j=-n_{max}}^{e+(t)_+-m_{min}} \delta^{(p)}_j-\sum_{i=3}^r q^{\alpha_i(1-t)}\frac{(q^{1-\mathfrak{b}+\alpha_i};q)_{\infty}}{(q^{\alpha_i-\mathfrak{a}_{[i]}};q)_{\infty}}\Phi \left(\begin{array}{c}
 q^{\mathfrak{b}-\alpha_i}\\ q^{1+\mathfrak{a}_{[i]}-\alpha_i}
\end{array} \middle| W\right)\\
&-Q(p) \theta(q)
\Psi_2(q)\,
\varphi
\left(
\begin{matrix}
q^{\mathfrak b-\alpha_1}\\
q^{1+p},
q^{1+\mathfrak a_{[1,2]}-\alpha_1}
\end{matrix}
\middle|W
\right) .
\end{align*}
Now, we can combine the two infinite series by breaking the first series into two parts: $k=0$ to $p-1$ and $p$ to $\infty$, and then using \eqref{eq:q-psi-over-gamma-negative} in the first part and shifting the summation index in the second, we obtain \eqref{eq: q-limiting second identity}.
\end{proof}

\begin{corollary}
Let $0<q<1$, $p\in\mathbb Z_{\geq0}$, $r=2$,
$\mathbf m=\mathbf n=(0,0)$, and $t=1$.
Put $x_i=\beta_i-\alpha_1,~ i=1,2,$ and assume that $x_i\notin\mathcal L_q$ for $i=1,2$.
If $W=q^{2+p-x_1-x_2},~ |W|<1$, then $\delta_0^{(p)}=1$ in
\eqref{eq: q-limiting second identity},
and the following identity holds:
\begin{align*}
& \sum_{k=0}^{p-1} \frac{ (-1)^{p-k-1} \Gamma_q(x_1-p+k)\Gamma_q(x_2-p+k) W^{k-p} }{ \Gamma_q(1+k) } q^{-\frac{(p-k-1)(p-k)}2} \frac{(q;q)_{p-k-1}} {(1-q)^{p-k}} \ln q\\ 
&+\sum_{k=0}^{\infty} \frac{ \Gamma_q(x_1+k)\Gamma_q(x_2+k) \Psi_3(k;q)W^k }{ \Gamma_q(1+p+k)\Gamma_q(1+k) }=\frac{(q;q)_\infty}
{Q(p)\theta(q)}-\Psi_4(q){}_2\varphi_1
\left(
\begin{matrix}
q^{x_1},q^{x_2}\\
q^{1+p}
\end{matrix}
\middle|W
\right),
\end{align*}
where
\begin{align*}
&\Psi_3(k;q)=\psi_q(1+k)+\psi_q(1+p+k)
-\psi_q(x_1+k)-\psi_q(x_2+k)
+p\ln q,\\
&\Psi_4(q)=\psi_q(x_1-p)-\psi_q(1-x_1+p)+ \psi_q(x_2-p)-\psi_q(1-x_2+p) -t\ln q.
\end{align*}
\end{corollary}

\begin{corollary}
Let $0<q<1$, $p\in\mathbb Z_{\geq0}$,
$r=2$, $\mathbf m=\mathbf n=(0,0)$, and $t=0$.
Put $x_i=\beta_i-\alpha_1$, $i=1,2$, and assume
that $x_i\notin\mathcal L_q$ for $i=1,2$.
Further, put $W=q^{1+p-x_1-x_2}$
and suppose that $|W|<1$. Since the sum over $i=3,\ldots,r$ is empty and
$(q^0;q)_\infty=0$, the term involving
$\delta_j^{(p)}$ in
\eqref{eq: q-limiting second identity} vanishes.
Applying the $q$-Gauss summation
\eqref{eq: q-gauss result 3}, we obtain
\begin{align*}
&
\sum_{k=0}^{p-1}
\frac{
(-1)^{p-k-1}
\Gamma_q(x_1-p+k)\Gamma_q(x_2-p+k)
W^{k-p}
}{
\Gamma_q(1+k)
}
q^{-\frac{(p-k-1)(p-k)}2}
\frac{(q;q)_{p-k-1}}{(1-q)^{p-k}}
\ln q
\nonumber\\
&\quad+
\sum_{k=0}^{\infty}
\frac{
\Gamma_q(x_1+k)\Gamma_q(x_2+k)
\Psi_{3}(k;q)W^k
}{
\Gamma_q(1+p+k)\Gamma_q(1+k)
}=-\Psi_{4}(q)
\frac{
\Gamma_q(x_1)\Gamma_q(x_2)
\Gamma_q(1+p-x_1-x_2)
}{
\Gamma_q(1+p-x_1)
\Gamma_q(1+p-x_2)
}.
\end{align*}
Further, if $p=0$ and $x_1=x_2=x$, where
$x\in\mathbb C\setminus\mathcal L_q$ satisfies
$|q^{1-2x}|<1$, then
\begin{align*}
&
\sum_{k=0}^{\infty}
\frac{(q^x;q)_k^2}{(q;q)_k^2}
\left[
\psi_q(1+k)-\psi_q(x+k)
\right]
q^{(1-2x)k}
=
\left[
\psi_q(1-x)-\psi_q(x)
\right]
\frac{\Gamma_q(1-2x)}
{\Gamma_q(1-x)^2}.
\end{align*}
\end{corollary}

\section*{Acknowledgment}
\noindent S.K.: The first author acknowledges Saint-Petersburg State University for research project 161726127. This work was also supported by the Moscow Center of Fundamental and Applied Mathematics, Agreement with the Ministry of Science and Higher Education of the Russian Federation, No. 075-15-2025-346.

\bibliographystyle{abbrv} 
\bibliography{references.bib}

@article {Kalmykov_Karp_Kuznetsov_2023,
    AUTHOR = {Kalmykov, S. I. and Karp, D. and Kuznetsov, A.},
     TITLE = {A new identity for the sum of products of the generalized
              basic hypergeometric functions},
   JOURNAL = {Ramanujan J.},
  FJOURNAL = {Ramanujan Journal. An International Journal Devoted to the
              Areas of Mathematics Influenced by Ramanujan},
    VOLUME = {61},
      YEAR = {2023},
    NUMBER = {2},
     PAGES = {391--414},
      ISSN = {1382-4090},
   MRCLASS = {33D15},
  MRNUMBER = {4588600},
       DOI = {10.1007/s11139-022-00598-w},
       URL = {https://doi.org/10.1007/s11139-022-00598-w},
}

@article{Jackson1904,
  author  = {Jackson, F. H.},
  title   = {A generalization of the functions $\Gamma(n)$ and $x^n$},
  journal = {Proceedings of the Royal Society of London},
  volume  = {74},
  year    = {1904},
  pages   = {64--72},
  doi     = {10.1098/rspl.1904.0082}
}

@article{Askey1978,
  author  = {Askey, Richard},
  title   = {The $q$-gamma and $q$-beta functions},
  journal = {Applicable Analysis},
  volume  = {8},
  number  = {2},
  year    = {1978},
  pages   = {125--141},
  doi     = {10.1080/00036817808839221}
}

@article{Kalmykov_Karp_Shukla_2026,
  author = {Kalmykov, Sergei and Karp, Dmitrii and Shukla, Vinay},
title = {Evaluation of terminating and non-terminating sums containing the digamma function},
journal = {Integral Transforms and Special Functions},
volume = {},
number = {},
pages = {},
year = {accepted},
publisher = {Taylor \& Francis},
doi = {10.1080/10652469.2026.2769472},
URL = {      https://doi.org/10.1080/10652469.2026.2769472
},
eprint = {        https://doi.org/10.1080/10652469.2026.2769472
   }
}

@article{KrattenthalerSrivastava1996,
  author  = {Krattenthaler, Christian and Srivastava, H. M.},
  title   = {Summations for basic hypergeometric series involving a $q$-analogue of the digamma function},
  journal = {Computers \& Mathematics with Applications},
  volume  = {32},
  number  = {3},
  year    = {1996},
  pages   = {73--91},
  doi     = {10.1016/0898-1221(96)00114-9}
}

@article{Miller2006,
  author  = {Miller, Allen R.},
  title   = {Summations for certain series containing the digamma function},
  journal = {Journal of Physics A: Mathematical and General},
  volume  = {39},
  number  = {12},
  year    = {2006},
  pages   = {3011--3020},
  doi     = {10.1088/0305-4470/39/12/010}
}

@article{Cvijovic2008,
  author  = {Cvijovi{\'c}, Djurdje},
  title   = {Closed-form summations of certain hypergeometric-type series containing the digamma function},
  journal = {Journal of Physics A: Mathematical and Theoretical},
  volume  = {41},
  number  = {45},
  year    = {2008},
  pages   = {455205},
  doi     = {10.1088/1751-8113/41/45/455205}
}

@article{AncaraniGasaneo2009,
  author  = {Ancarani, L. U. and Gasaneo, G.},
  title   = {Derivatives of any order of the Gaussian hypergeometric function ${}_2F_1(a,b,c;z)$ with respect to the parameters $a$, $b$ and $c$},
  journal = {Journal of Physics A: Mathematical and Theoretical},
  volume  = {42},
  number  = {39},
  year    = {2009},
  pages   = {395208},
  doi     = {10.1088/1751-8113/42/39/395208}
}

@article{Salem2013,
  author  = {Salem, Ahmed},
  title   = {Some properties and expansions associated with the $q$-digamma function},
  journal = {Quaestiones Mathematicae},
  volume  = {36},
  number  = {1},
  year    = {2013},
  pages   = {67--77},
  doi     = {10.2989/16073606.2013.779946}
}

@article{BergPetersen2013,
  author  = {Berg, Christian and Petersen, Helle Bjerg},
  title   = {On an iteration leading to a $q$-analogue of the digamma function},
  journal = {Journal of Fourier Analysis and Applications},
  volume  = {19},
  number  = {4},
  year    = {2013},
  pages   = {762--776},
  doi     = {10.1007/s00041-013-9271-8}
}

@article{Fejzullahu2017,
  author  = {Fejzullahu, Bujar Xh.},
  title   = {Parameter derivatives of the generalized hypergeometric function},
  journal = {Integral Transforms and Special Functions},
  volume  = {28},
  number  = {11},
  year    = {2017},
  pages   = {781--788},
  doi     = {10.1080/10652469.2017.1362635}
}

@article{ElBachraouiSandor2020,
  author  = {El Bachraoui, Mohamed and S{\'a}ndor, J{\'o}zsef},
  title   = {Some new sums of $q$-trigonometric and related functions through a theta product of Jacobi},
  journal = {International Journal of Number Theory},
  volume  = {16},
  number  = {8},
  year    = {2020},
  pages   = {1803--1817},
  doi     = {10.1142/S1793042120500931}
}

@article{Yamaguchi2026,
  author  = {Yamaguchi, Yuka},
  title   = {Basic hypergeometric identities derived from three-term relations},
  journal = {The Ramanujan Journal},
  volume  = {69},
  year    = {2026},
  pages   = {49},
  doi     = {10.1007/s11139-026-01326-4}
}

@incollection {Asena_Karp_2025,
    AUTHOR = {$\c${C}etinkaya, Asena and Karp, Dmitrii},
     TITLE = {On digamma series convertible into hypergeometric series},
 BOOKTITLE = {Classical hypergeometric functions and generalizations},
    SERIES = {Contemp. Math.},
    VOLUME = {818},
     PAGES = {3--23},
 PUBLISHER = {Amer. Math. Soc., [Providence], RI},
      YEAR = {[2025] \copyright 2025},
   MRCLASS = {33C20 (33B15)},
  MRNUMBER = {4901157},
       DOI = {10.1090/conm/818/16366},
       URL = {https://doi.org/10.1090/conm/818/16366},
}

@article {Salem_2014,
    AUTHOR = {Salem, A.},
     TITLE = {Complete monotonicity properties of functions involving
              {$q$}-gamma and {$q$}-digamma functions},
   JOURNAL = {Math. Inequal. Appl.},
  FJOURNAL = {Mathematical Inequalities \& Applications},
    VOLUME = {17},
      YEAR = {2014},
    NUMBER = {3},
     PAGES = {801--811},
      ISSN = {1331-4343},
   MRCLASS = {33D05 (26A48 26D07)},
  MRNUMBER = {3224835},
MRREVIEWER = {Sunil Dutt Purohit},
       DOI = {10.7153/mia-17-58},
       URL = {https://doi.org/10.7153/mia-17-58},
}

@book {Gasper_Rahman_2004,
    AUTHOR = {Gasper, George and Rahman, Mizan},
     TITLE = {Basic hypergeometric series},
    SERIES = {Encyclopedia of Mathematics and its Applications},
    VOLUME = {96},
   EDITION = {Second},
      NOTE = {With a foreword by Richard Askey},
 PUBLISHER = {Cambridge University Press, Cambridge},
      YEAR = {2004},
     PAGES = {xxvi+428},
      ISBN = {0-521-83357-4},
   MRCLASS = {33Dxx (05A30 05E35 33-01 33-02)},
  MRNUMBER = {2128719},
MRREVIEWER = {Shaun Cooper},
       DOI = {10.1017/CBO9780511526251},
       URL = {https://doi.org/10.1017/CBO9780511526251},
}

\end{document}